\documentclass[12pt,a4paper]{amsart}
\usepackage[top=35mm, bottom=30mm, left=30mm, right=30mm]{geometry}
\usepackage{mathptmx}
\usepackage{mathrsfs}
\usepackage{verbatim}
\usepackage{url}
\usepackage[all]{xy}
\usepackage{xcolor}
\usepackage[colorlinks=true,citecolor=blue]{hyperref}
\usepackage{amsmath,amsthm}
\usepackage{amssymb}
\usepackage{enumerate}
\usepackage{graphicx}
\usepackage{tikz}
\usetikzlibrary{arrows}
\usetikzlibrary{patterns}

\newtheorem{thm}{Theorem}[section]

\newtheorem{lem}[thm]{Lemma}
\newtheorem{prop}[thm]{Proposition}

\theoremstyle{definition}
\newtheorem{defin}[thm]{Definition}
\newtheorem{rem}[thm]{Remark}

\numberwithin{equation}{section}
\begin{document}
	
	
	\baselineskip=20pt
	

	\title{THE r-NEUTRALIZED ENTROPY FORMULA FOR ENDOMORPHISMS}

    \author[Y.~Zhu]{YUPENG ZHU}
	\address{School of Mathematics and Sciences, Soochow University, Suzhou, Jiangsu 215006, China}
	\email{20244007009@stu.suda.edu.cn}

	\thanks{}

\begin{abstract}
In this paper, we establish the  $r$-neutralized entropy formulas for $C^{2}$ endomorphisms. In the first part, we  prove the formula for invariant measures of expanding endomorphisms. In the second part, we extend the result to hyperbolic invariant measures of general non-degenerate endomorphisms by proving a subexponential local product structure with respect to $r$-neutralized Bowen balls. More precisely, we show that the $r$-neutralized local entropy coincides almost everywhere with the sum of the local metric entropy and $r$ times the pointwise dimension. Our results extend the $r$-neutralized entropy formula for diffeomorphisms  established by Dong and Qiao \cite{dong} to the non-invertible setting.
\end{abstract}

\keywords{r-neutralized entropy, hyperbolic measure, endomorphism, pointwise dimension,local product structure, inverse limit space}
\subjclass[2010]{}

\maketitle

\pagestyle{myheadings} \markboth{Y. Zhu}{THE r-NEUTRALIZED ENTROPY FORMULA OF ENDOMORPHISM}

\section{Introduction}

Entropy and dimension are two fundamental quantities in the study of dynamical systems. While entropy characterizes the dynamical complexity of invariant measures, dimension describes their local geometric structure. Understanding the relationship between these two quantities is one of the most important problems in smooth ergodic theory.

  The metric entropy is used to quantify the level of randomness, complexity and information growth rate of a dynamical system over time. The concept of metric entropy was first proposed by A. N. Kolmogorov \cite{1958A} and further developed by Sinai\cite{sinai1959concept} . For an invariant Borel probability measure $\mu$, Brin and Katok \cite{BrinKatok1983} established a local entropy formula, which states that for $\mu$-a.e. $x\in M$,
\begin{center}
    $h_{\mu}(f,x)=\displaystyle\lim_{\rho\rightarrow 0}\limsup_{n\rightarrow \infty}-\frac{1}{n}\log\mu(B_{n}(x,\rho))$,
\end{center}
  where $B_n(x,\rho)$ denotes the Bowen ball of length $n$ and radius $\rho$. Moreover, the metric entropy satisfies $h_{\mu}(f)=\int_M h_{\mu}(f,x)d\mu(x)$.

  Pointwise dimension shows the complexity of the local geometric structure of the invariant probability measure in the dynamical system. Following the pioneering work of L.Young \cite{young1982dimension}, the relationship between dimension, entropy and Lyapunov exponents has become an important topic in the dimension theory of dynamical systems;(see \cite{eckmann1985ergodic,farmer1983dimension,young1995ergodic}) for related developments.  Given a probability measure $\mu$ and  a point $x$ , the pointwise dimension of $\mu$ at $x$ is defined by
   \begin{center}
$d_{\mu}(x)=\displaystyle\lim_{\rho\rightarrow 0}\frac{\log\mu(B(x,\rho))}{\log \rho}$ .
   \end{center}
   whenever the limit exists.
   
  For $C^2$ diffeomorphisms, F. Ledrappier and L.Young \cite{ledrappier1985metric1,ledrappier1985metric2} established a fundamental relationship between metric entropy, Lyapunov exponents and the dimensions of conditional measures along unstable manifolds. Based on their dimension theory, L. Barreira, Y. Pesin, and J. Schmeling  \cite{barreira1999dimension} showed the existence and structure of pointwise dimensions for hyperbolic invariant measures of $C^{1+\alpha}$ diffeomorphisms and established the dimension formula
   \begin{center}
       $d_\mu(x)=d_\mu^s(x)+d_\mu^u(x),
\quad\text{for }\mu\text{-a.e. }x$,
   \end{center}
     where $d^s_{\mu}(x)$ and $d^u_{\mu}(x)$ denote the stable and unstable pointwise dimensions, respectively. 
   
   Corresponding entropy and dimension theories have also been developed for non-invertible systems; see \cite{qian2008entropy,qian2009smooth,qian2009srb,Shu2009TheME}. For invariant measures of $C^2$ expanding endomophisms, M. Qian and J. Xie \cite{qian2008entropy} proved that
   \begin{center}
      $d_\mu(x)=\delta^u(\hat x),
\quad\text{for }\hat\mu\text{-a.e. }\hat x$,
   \end{center}
   where $\hat\mu$ is the lift of $\mu$ to the inverse limit space, $x=\pi(\hat x)$, and $\delta^{u}(\hat{x})$ is the unstable dimension of the corresponding conditional measures on the inverse limit space. For hyperbolic invariant measures of general non-degenerate $C^2$ endomorphisms, L. Shu\cite{shu2010dimension} established the dimension formula
   \begin{center}
      $d_\mu(x)=d_\mu^s(x)+\delta^u(\hat x),
\quad\text{for }\hat\mu\text{-a.e. }\hat x$.
   \end{center} 
   
While local entropy describes the local dynamical complexity of an invariant measure, pointwise dimension characterizes its local geometric complexity. It is therefore natural to find a quantity that links entropy and dimension.

Ben Ovadia and Rodriguez-Hertz \cite{ovadia2023neutralized} introduced the notion of neutralized local entropy to overcome geometric difficulties arising in the analysis of classical Bowen balls. By allowing the radii of Bowen balls to decrease exponentially, one can neutralize subexponential effects associated with non-uniform hyperbolicity. This approach makes it possible to establish suitable covering and density lemmas for Bowen balls and provides useful tools for the dimension theory of invariant measures. The neutralized local entropy is defined by
\begin{center}
  $\tilde{h}_{\mu}(f,x)=\displaystyle\lim_{r\rightarrow0}\displaystyle\limsup_{n\rightarrow\infty}-\frac{1}{n}\log\mu(B_{n}(x,e^{-nr}))$.  
\end{center}

Motivated by this notion, Dong and Qiao \cite{dong} further investigated the local entropy associated with neutralized Bowen balls for a fixed parameter $r>0$. More precisely, they defined the $r$-neutralized local entropy by
\begin{center}
    $h_{\mu}^{r}(f,x)=\displaystyle\limsup_{n\rightarrow\infty}-\frac{1}{n}\log\mu(B_{n}(x,e^{-nr}))$.
\end{center}
 For hyperbolic invariant measures of $C^{1+\alpha}$ diffeomorphisms, they established the entropy formula 
\begin{center}
    $h_\mu^r(f,x)=h_\mu(f,x)+rd_\mu(x),
\quad\text{for }\mu\text{-a.e. }x$.
\end{center}
This formula provides a quantitative connection between local entropy and pointwise dimension. Thus it plays a key role in the study of entropy and dimension.

A natural question is whether the entropy formula established in \cite{dong} still holds for endomorphisms.  The principal difficulty arises from the non-uniqueness of prehistories. Unlike in the invertible setting, unstable manifolds of an endomorphism may depend on the choice of prehistory. By passing to the inverse limit space, we obtain an invertible extension of the original dynamical system; (see \cite{qian2009smooth,smale1967differentiable}) for the relevant background. However, the $r$-neutralized Bowen balls are defined on the original manifold. The main difficulty is to relate their measures to the geometric and measure-theoretic structures of the inverse limit space.

Our first result establishes the $r$-neutralized entropy formula for invariant measure of $C^2$ expanding endomorphisms. Since all Lyapunov exponents are positive in this setting, our approach requires the Ledrappier–Young theory developed in the inverse limit setting (see \cite{qian2008entropy,qian2009smooth}). By establishing a relationship between the $r$-neutralized local entropy on the original manifold and that of the unstable conditional measures on the inverse limit space, we obtain the desired entropy formula.

Our second result extends the $r$-neutralized entropy formula to invariant hyperbolic measure of general non-degenerate $C^2$ endomorphisms. In this setting, the stable manifolds are determined by forward orbits, but the unstable manifolds may depend on prehistories. Consequently, the stable and unstable conditional measures must be treated differently. The main proof method is to establish a subexponential local product structure with respect to $r$-neutralized Bowen balls. To establish this structure, we constructed an adapted measurable partition inspired by  \cite{barreira1999dimension}\cite{shu2010dimension} and proved the suitable covering and density lemmas for $r$-neutralized Bowen balls in the non-invertible setting. Combining this local product structure with the dimension theory for invariant measures of endomorphisms, we establish the $r$-neutralized entropy formula in this setting.

 \subsection{main result}
Next we describe the main results of this paper. Firstly, we get the $r$-neutralized local entropy formula result under expanding endomorphism withinvariant (or ergodic) measure. 
\begin{thm}	\label{1.1}
	Let  $f:M\rightarrow M$ be a $C^{2}$ expanding endomorphism on a closed Riemannian manifold M and $\mu$ is the $f$-invariant Borel probability measure. Given $r>0$, then for $\mu$-a.e. $x\in M$, we have $h^r_{\mu}(f,x)=\underline{h}_{\mu}^r(f,x)$ and
    \begin{center}
$h_{\mu}^{r}(f,x)=h_{\mu}(f,x)+rd_{\mu}(x)$.
    \end{center}
     In particular, if $\mu$ is ergodic, then we have
    \begin{center}
$h_{\mu}^{r}(f,x)=h_{\mu}^{r}(f)=h_{\mu}(f)+rd_{\mu}$.
    \end{center}
    for$\mu$-a.e. $x\in M$.
\end{thm}

Similarly, we obtain the $r$-neutralized local entropy formula result under general endomorphism with invariant (or ergodic) hyperbolic measure.

\begin{thm}\label{1.2}
	Let  $f:M\rightarrow M$ be a $C^{2}$  non-degenerate endomorphism on a closed Riemannian manifold M and $\mu$ is the $f$-invariant hyperbolic Borel probability measure. Given $r>0$, then for $\mu$-a.e. $x\in M$, we have $h^r_{\mu}(f,x)=\underline{h}_{\mu}^r(f,x)$ and
    \begin{center}
$h_{\mu}^{r}(f,x)=h_{\mu}(f,x)+rd_{\mu}(x)$.
    \end{center}
    In particular, if $\mu$ is ergodic, then we have
    \begin{center}
$h_{\mu}^{r}(f,x)=h_{\mu}^{r}(f)=h_{\mu}(f)+rd_{\mu}$.
    \end{center}
    for$\mu$-a.e. $x\in M$.
\end{thm}

\section{Preliminaries}

\subsection{inverse limit space }\label{section2.1}

 Let  $f:M\rightarrow M$ be a $C^{2}$ endomorphism  and $\mu$ is the $f$-invariant Borel probability measure. We
define the inverse space of $f$ as 
\begin{center}
$\hat{M}=\{\hat{x}=\{x_{n}\}_{n\in \mathbb{Z}}:x_{n}\in M, f x_{n}=x_{n+1},\forall n\in \mathbb{Z} \}$
\end{center}

and  the metric of 
$\hat{M}$ as
\begin{center}
    $\hat{d}(\hat{x},\hat{y})=\Sigma^{+\infty}_{-\infty}=2^{-|n|} d(x_{n},y_{n})$.
\end{center}
Let $\pi$ is the projection mapping from $\hat{M}\rightarrow M$,i.e.
\begin{center}
    $\pi(\hat{x})=x=x_0$
\end{center}
and let$\hat{f}:\hat{M}\rightarrow \hat{M}$ denote left shift homeomorphism. For convenience, we will denote $x_0$ simply as $x$ in this paper.

According to \cite{rohlin1967lectures}  , there exists unique $\hat{f}$-invariant measure $\hat{\mu}$ on $\hat{M}$ with $\hat{\mu} \circ \pi^{-1}=\mu$.

$\forall x\in M$, let$\lambda_{1}>\lambda_{2}>\cdots>\lambda_{r(x)}$ be the Lyapunov exponents of $\mu$ at $x$ , and let $m_{i}(x)$ be the multiplicities of $\lambda_{i}(x),i=1,\cdots,r(x)$. Let us assume that $\log|det(T_{x}f)|\in L^{1}(M,\mu)$.So $T_{x}f$ is integrable . We consider $(\hat{M},\hat{f},\hat{\mu})$ which is called the inverse limit space of $(M,f,\mu)$.

According to Oseledec multiplicative ergodic theorem\cite{oseledec1968multiplicative}, for any $\epsilon >0$, there exists a $\hat{f}$-invariant Borel set $\hat{\Lambda}\subset \hat{M}$ with$\hat{\mu}(\hat{\Lambda})>1-\epsilon$ such that $\forall \hat{x}\in \hat{\Lambda} $, there is a splitting of $T_{x}M$

\begin{center}
    $T_{x}M=E_{1}(\hat{x})\bigoplus E_{2}(\hat{x})\bigoplus\cdots\bigoplus E_{r(x)}(\hat{x})$.

    \end{center}
    
with $\dim E_{i}(\hat{x})=m_{i}(x)$,such that for any non-zero vector $v\in E_{i}(\hat{x})$ ,we have

\begin{center}
   $ \displaystyle\lim_{n\rightarrow \infty}\frac{1}{n}\log |T_{\hat{x}}f^{n}(v)|=\lambda_{i}(x)$.
\end{center}
where

\begin{equation}
T_{\hat{x}}f^{n}=\left\{
\begin{aligned}
&T_{x}f^{n},  &n>0\\
&I,  &n=0\\
&(T_{x_{n}}f^{-n})^{-1},  &n<0
\end{aligned}
\right.
\end{equation}

\begin{rem}
For any $\hat{x} \in\hat{M}$ , $f$ is locally invertible along the orbit $\{x_{i}\}_{i\in\mathbf{Z}}$ . From this we can get

 \begin{center}
     $f_{\hat{x}}^{-1}\circ f=I$ ,  $f\circ f_{\hat{x}}^{-1}=I$.
 \end{center}
 on certain neigbors of $x$ to $x_{-1}$.
 Let $f^{-n}_{\hat{x}}=f^{-1}_{\hat{f}^{-n+1}\hat{x}}\circ \cdots\circ f_{\hat{x}}^{-1}$ when $n>0$ with $f^{0}_{\hat{x}}=I$. For more details, see\cite{shu2010dimension}or\cite{qian2008entropy}.
\end{rem}

\subsection{Dimension theory of measure}

In this section we will introduce some dimension theory of invariant measures , this paper will use some of the theoretical knowledge in this part when describing the main results and proofs them. 

\begin{defin}
For inverse limit space $(\hat{M},\hat{f},\hat{\mu})$ of $(M,f,\mu)$. Given $\hat{x}\in \hat{\Lambda}$, let $u=u(x)=\max\{i:1\leq i\leq r(x),\lambda_{i}(x)>0\}$ .$\forall 1\leq i\leq u(x)$,we can define
\begin{center}
    $\tilde{W_{i}}(\hat{x})=\{\hat{y}\in \hat{M}:\displaystyle \limsup_{n\rightarrow\infty}\frac{1}{n}\log d(x_{-n},y_{-n})\leq -\lambda_{i}(x)\}$
\end{center}
which called $i^{th}$ unstable foliation of $\hat{x}$. Let $W_{i}(\hat{x})=\pi \tilde{W_{i}}(\hat{x})$ , that called  unstable manifold in M at $\hat{x}$.  
\end{defin}

   With the definition of the unstable foliation, we then define the measurable partitions on each one.

   \begin{defin}\label{50}
       A measurable partition $\zeta_{i}$ of $\hat{M}$ is said to be subordinate to $i^{th}$ unstable manifold ,if for $\hat{\mu}$-a.e.$\hat{x}$
\begin{center}
    \begin{description}
\item[(1)] $\pi$ restricted to $\zeta_{i}(\hat{x})$ is bijective;\label{50}
\item[(2)]there exists a $C^{1}$ embedded submanifold  $V_{i,\hat{x}}\subset W_{i}(\hat{x}) $ such that $U\subset\pi\zeta_{i}(\hat{x})\subset V_{i,\hat{x}}$, where $U\subset V_{i,\hat{x}}$ is a open neighborhood of $x$ .
\end{description}
\end{center}
       
   \end{defin}
For the invariant measure $\hat{\mu}$, we define the pointwise dimension along each $W_{i}(\hat{x})$ at $\hat{x}$.This is an important concept required for this article.

Let $\zeta_{1}>\cdots>\zeta_{u}$ be a sequence measurable partition of $\hat
{M}$ and $\zeta_{i}$ is subordinate to the $W_{i}$ .

Given $r>0$, $\forall \hat{x}\in \hat{\Lambda}$ , define
\begin{center}
    $\tilde{B}^{i}(\hat{x},r)=\{\hat{y}:d^{i}_{\hat{x}}(\hat{x},\hat{y})<r\}$
\end{center}
where the metric $d^{i}_{\hat{x}}$ is defined on $\zeta_{i}(\hat{x})$ .

Now we can define 
\begin{center}
    $\tilde{B}^{i}(\hat{x},r)=\tilde{B}(\hat{x},r)\cap \zeta_{i}(\hat{x})$.
\end{center}

For each $W_{i}(\hat{x})$ and $\zeta_{i}(\hat{x})$, we  define conditional measures of $\hat{\mu}$ with $\zeta_{i}$ as $\{\hat{\mu}^{i}_{\hat{x}}\}$.

With the above concepts, we will give the definition of pointwise dimension of $\hat{\mu}$ along $W_{i}(\hat{x})$ at $\hat{x}$.

\begin{defin}
    Given $\hat{x}\in \hat{\Lambda}$ , we define the lower pointwise dimension and upper pointwise dimension of $\hat{\mu}$ along $W_{i}(\hat{x})$ at $\hat{x}$ by
    \begin{center}
        $\underline{\delta}_{i}(\hat{x},\zeta_{i})=\displaystyle \liminf_{r\rightarrow 0}\frac{\log \hat{\mu}^{i}_{\hat{x}}(\tilde{B}^{i}(\hat{x},r))}{\log r}$,
    \end{center}
\begin{center}
    $\overline{\delta}_{i}(\hat{x},\zeta_{i})=\displaystyle \limsup_{r\rightarrow 0}\frac{\log \hat{\mu}^{i}_{\hat{x}}(\tilde{B}^{i}(\hat{x},r))}{\log r}$.
\end{center}
     when the limit exist, i.e.$\overline{\delta}_{i}(\hat{x},\zeta_{i})=\underline{\delta}_{i}(\hat{x},\zeta_{i})$ .We say it's the pointwise dimension of $\hat{\mu}$ along $W_{i}(\hat{x})$ at $\hat{x}$.
\end{defin}

\begin{prop}
    If $\zeta_{i}$ is an increasing generator subordinate to $W_{i}$, then
\begin{center}
     $\overline{\delta}_{i}(\hat{x},\zeta_{i})=\underline{\delta}_{i}(\hat{x},\zeta_{i})=\delta_{i}(\hat{x}), $ for $\hat{\mu}$-a.e.$\hat{x}$.
\end{center}
   This proposition states that $\delta_{i}(\hat{x})$  only depends on $x$ and not on $\zeta_{i}$ .
\end{prop}

When $\mu$ is hyperbolic measure , Let $\Lambda$ be the full measure set of $(M,f,\mu)$  that satisfy Oseledec's theorem.   $\forall x \in \Lambda$ ,  we can  define the stable manifold at $x$ by
\begin{equation}\label{16}
     W^{s}(x)=\{y:\displaystyle\limsup_{n\rightarrow\infty}\frac{1}{n}\log d(f^{n}x,f^{n}y)<0\}.
\end{equation}
A measurable partition $\zeta^{s}$ is called subordinate to the stable manifold $W^{s}$ if $\zeta_{s}(x)\subset W^{s}(x)$ and $\zeta^{s}(x)$ contains an open neighborhood of $x$ in $V^{s}(x)$ for $\mu$-a.e.$x$ ,where $V^{s}(x) $ denote a $C^{1,1}$ embedded submanifold of $W^{s}(x)$.

Then for any $x\in \Lambda$, we can define condition measure of $\mu $ associated $\zeta^{s}$ as $\{\mu^{s}_{x}\}$.

From above definition, $\forall x\in \Lambda$ , we now define stable pointwise of $\mu$ at $x$ .

\begin{defin}
     Given $r>0$, $\forall x \in \Lambda$, define
     \begin{center}
          $\underline{d}_{\mu}^{s}(x,\zeta^{s})=\displaystyle \liminf_{r\rightarrow 0}\frac{\log \mu^{s}_{x}(B^{s}(x,r))}{\log r}$,
     \end{center}

     \begin{center}
         $\overline{d}_{\mu}^{s}(x,\zeta^{s})=\displaystyle \limsup_{r\rightarrow 0}\frac{\log \mu^{s}_{x}(B^{s}(x,r))}{\log r}$.
     \end{center}
    where $B^{s}(x,r)=B(x,r)\cap \zeta^{s}(x)$. 
\end{defin}
Recalling \cite{shu2010dimension} tell us for $\mu$-a.e.$x\in \Lambda$,

\begin{center}
$\overline{d}_{\mu}^{s}(x,\zeta^{s})=\underline{d}^{s}_{\mu}(x,\zeta^{s})=d^{s}_{\mu}(x)$.    
\end{center}
   We call it stable pointwise dimension of $\mu$ at $x$. 

   Simliarly, we can define unstable pointwise dimension of $\hat{\mu}$ at $\hat{x}$.
   Given $\hat{x}\in \Lambda$, we define the unstable foliation and unstable manifold at $\hat{x}$ by
   \begin{equation}\label{17}
    \tilde{W^{u}}(\hat{x})=\{\hat{y}\in \hat{M}:\displaystyle \limsup_{n\rightarrow\infty}\frac{1}{n}\log d(x_{-n},y_{-n})<0\},
\end{equation}

\begin{equation}\label{18}
    W^{u}(\hat{x})=\pi\tilde{W^{u}}(\hat{x}).
\end{equation}
Obviously, $W^{u}(\hat{x})=W_{u}(\hat{x})$ and $\tilde{W}^{u}(\hat{x})=\tilde{W}_{u}(\hat{x})$. Therefore, $\zeta^{u}$ is actually a measurable partition that subordinate to unstable manifold $W^{u}$ . To unify with the stable manifold,  we write it as $\zeta^{u}$. So we can define condition measures of $\hat{\mu}$ associate $\zeta^{u}$ as $\{\hat{\mu}_{\hat{x}}^{u}\}$ and the unstable ball $\tilde{B}(x,r)=B(x,r)\cap \zeta^{u}(x)$.

Now we give the definition of unstable pointwise dimension of $\hat{\mu}$ at $\hat{x}$.
\begin{defin}
    Given $\hat{x}\in\hat{\Lambda}$ ,define

     \begin{center}
          $\underline{d}^{u}_{\hat{\mu}}(\hat{x},\zeta^{u})=\displaystyle \liminf_{r\rightarrow 0}\frac{\log \mu^{u}_{\hat{x}}(\tilde{B}^{u}(x,r))}{\log r}$,
     \end{center}

     \begin{center}
          $\overline{d}_{\hat{\mu}}^{u}(\hat{x},\zeta^{u})=\displaystyle \limsup_{r\rightarrow 0}\frac{\log \mu^{u}_{\hat{x}}(\tilde{B}^{u}(x,r))}{\log r}$,
     \end{center}
\end{defin}

According to definition 2.4 and proposition 2.5 , if $\zeta^{u}$
is an increasing generator ,then $\underline{d}_{\hat{\mu}}^{u}(\hat{x},\zeta^{u})=\overline{d}^{u}_{\hat{\mu}}(\hat{x},\zeta^{u})=d^{u}_{\hat{\mu}}(x)$.

\subsection{$r$-neutralized entropy}
In this section, we introduce the relevant definitions and properties of $r$-neutralized entropy, which is the core content of this paper.

Given $n\in\mathbf{N},r>0$,and $x\in M$, the $r$-neutralized Bowen ball $B_{n}(x,e^{-nr})$ is defined by

\begin{center}
    $B_{n}(x,e^{-nr})=\{y\in M:d(f^{i}x,f^{i}y)<e^{-nr},0\leq i\leq n-1\}$
\end{center}

Brin-Katok \cite{BrinKatok1983} proved that  $\forall \mu\in \mathcal{M}(f,M)$ , for$\mu$-a.e.$x\in M$.
\begin{center}
    $\displaystyle\lim_{\epsilon\rightarrow 0}\displaystyle\limsup_{n\rightarrow\infty}-\frac{1}{n}\log\mu(B_{n}(x,\epsilon))=\displaystyle\lim_{\epsilon\rightarrow 0}\displaystyle\liminf_{n\rightarrow\infty}-\frac{1}{n}\log\mu(B_{n}(x,\epsilon))=h_{\mu}(f,x)$ 
\end{center}

Now,we replace the Bowen ball with the $r$-neutralized Bowen ball, this gives the definition of $r$-neutralized entropy .

\begin{defin}\label{2.8}
    Given $r>0$ and $x\in M$, $\forall \mu\in \mathcal{M}(f,M)$ , we define the  $r$-neutralized local entropy and the lower $r$-neutralized local entropy by
    \begin{center}
        $h^{r}_{\mu}(f,x)=\displaystyle\limsup_{n\rightarrow\infty}-\frac{1}{n}\log\mu(B_{n}(x,e^{-nr}))$ ,
    \end{center}
   \begin{center}
       $\underline{h}^{r}_{\mu}(f,x)=\displaystyle\liminf_{n\rightarrow\infty}-\frac{1}{n}\log\mu(B_{n}(x,e^{-nr}))$.
   \end{center}
\end{defin}

From the above definition, we can see that $h^{r}_{\mu}(f,x)$ and $\underline{h}^{r}_{\mu}(f,x)$ are $f$-invariant ,and for $\mu$-a.e.$x$ ,they're constant.

Now,we give the definition of $r$-neutralized  entropy and lower $r$-neutralized  entropy by
\begin{center}
    $h_{\mu}^{r}(f)=\int h^{r}_{\mu}(f,x)d\mu$,
    \end{center}
\begin{center}

    $\underline{h}_{\mu}^{r}(f)=\int \underline{h}^{r}_{\mu}(f,x)d\mu$.
\end{center}
Obviously, when $\mu$ is ergodic , then for $\mu$-a.e. $x$ , we have
\begin{center}
    $h_{\mu}^{r}(f)=\displaystyle\limsup_{n\rightarrow\infty}-\frac{1}{n}\log\mu(B_{n}(x,e^{-nr}))$ , $\underline{h}_{\mu}^{r}(f)=\displaystyle\liminf_{n\rightarrow\infty}-\frac{1}{n}\log\mu(B_{n}(x,e^{-nr}))$
\end{center}

\begin{rem}
   According to the definition , unlike local entropy, $r$-neutralized local entropy and lower $r$-neutralized local entropy depend on metric $d$ . But they are independent on Riemannian metric of smooth system because the local entropy and pointwise dimension are both independent of Riemannian metric .
\end{rem}

\section{expanding endomorphism }
In this section , we consider the situation that $f:M\rightarrow M$ is an $C^{2}$ expanding endomorphism.

In Definition \ref{2.8}, we define $r$-neutralized local entropy of $f$ with respect to the invariant measure. Since $f$ is non-invertible, we will consider its $r$-neutralized local entropy in inverse limit space.

Let $\mu$ be the ergodic $f$-invariant measure.  Since $f$ is an expanding mapping, For $\mu$-a.e. $x\in M$, it shows that all Lyapunov exponents of $\mu$ at $x$ are positive. So after lifting $f$ to the inverse limit space, it corresponds to $\hat{f}|_{\tilde{W}^{u}(\hat{x})}$. Put $\hat{\mu}\circ\pi^{-1}=\mu$ and  $(\hat{M},\hat{f},\hat{\mu})$ is the inverse limit space of $(M,f,\mu)$. Take $\zeta^{u}$ as a measurable partition subordinate to the unstable foliation $W^{u}$. Let $\{\hat{\mu}^{u}_{\hat{x}}\}$ are condition measures of $\hat{\mu}$ with $\zeta^{u}$. For details on the construction of the $\zeta^{u}$, please refer to the Appendix \ref{appendixA}.

  For a given $n\in\mathbb{N}$, $r>0$, $\forall \hat{x}\in\hat{M}$, We define the $r$-neutralized local entropy of $\hat{f}$ with respect to $\hat{\mu}_{\hat{x}}^{u}$ by 
\begin{equation}
h_{\hat{\mu}_{\hat{x}}^{u}}^{r}(\hat{f},\hat{x})=\displaystyle\limsup_{n\rightarrow\infty}-\frac{1}{n}\log\hat{\mu}^{u}_{\hat{x}}(\tilde{B}_{n}(\hat{x},e^{-nr})).    
\end{equation}

\begin{equation}
    \underline{h}_{\hat{\mu}_{\hat{x}}^{u}}^{r}(\hat{f},\hat{x})=\displaystyle\liminf_{n\rightarrow\infty}-\frac{1}{n}\log\hat{\mu}_{\hat{x}}^{u}(\tilde{B}_{n}(\hat{x},e^{-nr}))
\end{equation}

\subsection{The case of ergodic measure}
To prove Theorem\ref{1.1}, we firstly  prove the case that the $\mu$ is ergodic. 
 We assume $\mu$ is ergodic, then $h_{\hat{\mu}^{u}_{\hat{x}}}^{r}(\hat{f},\hat{x})=h_{\hat{\mu}^{u}_{\hat{x}}}^{r}(\hat{f})$ for $\hat{\mu}$-a.e.$\hat{x}$.

\begin{prop}\label{3.1}
    $f:M\rightarrow M$ is a $C^{2}$ non-degenerate endomorphism, $\mu$ is an $f-$ergodic measure with at least one positive Lyapunov exponent. Then for a given $r>0$ ,  for $\hat{\mu}$-a.e. $\hat{x}$,
    \begin{center}
         $h_{\hat{\mu}^{u}_{\hat{x}}}^{r}(\hat{f})=\displaystyle\lim_{n\rightarrow\infty}-\frac{1}{n}\log\hat{\mu}^{u}_{\hat{x}}(\tilde{B}_{n}^{u}(\hat{x},e^{-nr}))=h_{\hat{\mu}}(\hat{f})+r\delta^{u}$. 
    \end{center}
   
\end{prop}
\begin{proof}
    The result follows by adapting the proof of Corollary 3.4 \cite{tubular} to the inverse limit space. Its proof is essentially leafwise and relies on the conditional entropy formula, Ledrappier-Young theory and Pesin theory.  \cite{qian2008entropy} \cite{qian2009smooth}, proved that these theories still hold in inverse limit space. Thus, we can extend the proof of ]\cite{tubular} to our situation.
\end{proof}

This Proposition shows that the $r$-neutralized entropy of $\hat{f}$ is the sum of its metric entropy and unstable pointwise dimension multiplies by $r$.
 
Recalling \cite{qian2008entropy}, when $f$ is an expanding map, we have

 \begin{equation}
     h_{\hat{\mu}}(\hat{f})=h_{\mu}(f), \label{2}
 \end{equation}

 \begin{equation}
       \delta^{u}(\hat{x})=d_{\mu}(x)\equiv const .\label{3}
 \end{equation}
 for $\hat{\mu}$-a.e. $\hat{x}$ is true. Therefore , we'd like to consider the relationship between $h_{\mu}^{r}(f)$ and $h_{\hat{\mu}}^{r}(\hat{f})$.

For inverse limit spaces$(\hat{M},\hat{f})$, pesin block is still exist, therefore we can obtain the following lemma  from\cite{qian2008entropy} lemma 3.1 and\cite{ovadia2023neutralized}lemma2.3.
\begin{lem}\label{lem3.2}
    Let $f:M\rightarrow M$ be a $C^{2}$ endomorphism, $\mu$ be a $f$-invariant Borel probability measure on $M$, put $\hat{\mu}$ such that $\hat{\mu}\circ\pi^{-1}=\mu$. Give a Borel measurable set $\hat{A}\subset\hat{M}$ with $\hat{\mu}(\hat{A})>0$, then we have
    \begin{center}
        $\displaystyle\lim_{n\rightarrow\infty}-\frac{1}{n}\log\frac{\hat{\mu}_{\hat{x}}^{u}(\tilde{B}^{u}_{n}(x,e^{-nr})\cap\hat{A})}{\hat{\mu}_{\hat{x}}(\tilde{B}^{u}_{n}(x,e^{-nr}))}=0$
    \end{center}
    for $\hat{\mu}$-a.e.$\hat{x}\in\hat{A}$.
\end{lem}

 \begin{prop}\label{3.2}
Give $ r>0$ ,  for $\hat{\mu}$-a.e. $\hat{x}$,
 \begin{center}
      $h_{\mu}^{r}(f)=\displaystyle\lim_{n\rightarrow \infty}-\frac{1}{n}\log\mu(B_{n}(x,e^{-nr}))=\displaystyle\lim_{n\rightarrow \infty}-\frac{1}{n}\log\hat{\mu}^{u}_{\hat{x}}(\tilde{B}_{n}^{u}(\hat{x},e^{-nr}))= h_{\hat{\mu}^{u}_{\hat{x}}}^{r}(\hat{f})$.
 \end{center}
    
 \end{prop}
\begin{proof}
         According to (1) of definition \ref{50}, give $r>0$, we have
\begin{center}
    $\tilde{B}^{u}_{n}(\hat{x},e^{-nr})=\pi^{-1}B_{n}(x,e^{-nr})\cap\tilde{W}^{u}(\hat{x})$,
\end{center}
    \begin{center}
        $\tilde{B}^{u}_{n}(\hat{x},e^{-nr})\cap\zeta^{u}(\hat{x})=\pi^{-1}B_{n}(x,e^{-nr})\cap\zeta^{u}(\hat{x})$.
    \end{center}
Therefore, 
\begin{equation}\label{1}
    \hat{\mu}^{u}_{\hat{x}}(\tilde{B}_{n}^{u}(\hat{x},e^{-nr}))=\hat{\mu}^{u}_{\hat{x}}(\pi^{-1}B_{n}(x.e^{-nr})).
\end{equation}

Since $f$ is a $C^{2}$ expanding endomorphism and $M$ is compact, there exsits $\lambda\in(0,1)$ and $\epsilon_0>0$ such that for each local inverse branch of $f$ is well defined on a $\epsilon_0$-neighborhood and 
\begin{equation}\label{44}
     d(f^{-1}x,f^{-1}y)\leq e^{-\lambda}d(x,y)
\end{equation}

 whenever $d(x,y)<\epsilon_0$. We may assume $\epsilon_0<1$.
 
 let E be the $\frac{\epsilon_{0}}{2}$-separate set with the maximum number of elements in M, and $\beta$ be a finite partition of M such that $\forall x\in E$, 
\begin{center}
    $int(\beta(x))=\{y\in M:d(x,y)\leq d(z,y),z\in E\backslash\{x\}\}$.
\end{center}
Then
\begin{center}
    $diam\beta(x)\leq\epsilon_{0}$, for any $x\in M$.
\end{center}
 Let $\alpha=\pi^{-1}\beta$ be a partition of $\hat{M}$.It's clear that
 \begin{center}
     $diam\pi(\alpha(\hat{x}))\leq\epsilon_{0}$, for any $\hat{x}\in\hat{M}$.
 \end{center}
For a given $r>0$, put $k_n$ be the integer part of $1+\frac{nr}{\lambda}$  . Take  $q_{n}(\hat{x})=\alpha^{n+k_{n}}_{0}(\hat{x})$, by the choice of $\epsilon_0$ we calim that 
\begin{equation}
    diam \pi(q_{n}(\hat{x}))\leq e^{-nr}
\end{equation}

Indeed, if $\hat{y},\hat{z}\in q_{n}(\hat{x})$, then, $\forall 0\leq i\leq n-1$, 
\begin{center}
    $f^iy,f^iz,\cdots,f^{i+k_n}y,f^{i+k_n}z$ 
\end{center}
follow the same local inverse branches, and $d(f^{i+k_n}y,f^{i+k_n}z)\leq\epsilon_0$. 

Thus by (\ref{44})
\begin{align*}
      d(f^iy,f^iz)&\leq e^{-k_n\lambda}d(f^{i+k_n}y,f^{i+k_n}z)\\
    &\leq\epsilon_0e^{-k_n\lambda}\\
    &\leq e^{-nr}
\end{align*}

Obviously, $\beta$ is a generator with respect to f. According to the SMB theorem, we have
\begin{equation}\label{6}
     \displaystyle\lim_{n\rightarrow\infty}-\frac{1}{n+k_n}\log\hat{\mu}(q_{n}(\hat{x}))=h_{\hat{\mu}}(\hat{f},\alpha)=h_{\mu}(f,\beta)=h_{\mu}(f)=h,
\end{equation}

\begin{equation}\label{7}
     \displaystyle\lim_{n\rightarrow\infty}-\frac{1}{n+k_n}\log\hat{\mu}^{u}_{\hat{x}}(q_{n}(\hat{x}))=h.
\end{equation}
for $\hat{\mu}$-a.e. $\hat{x}$.

$\forall \epsilon >0$, there exist $C_{0}>1$, $\Gamma\subset M$ with $\mu(\Gamma)>1-\epsilon/2$, such that for each $x\in\Gamma$, there are two subsequences $\{n_{k}\}$ ,$\{n^{\prime}_{k}\}$ , satisfying
    \begin{equation}\label{4}
       \mu(B_{n_j}(x,2e^{-n_{j}r}))\leq C_{0}e^{-n_{j}(h_{\mu}^{r}-\epsilon)},
    \end{equation}
    
	\begin{equation}\label{5}
	    \mu(B_{n^{\prime}_j}(x,e^{-n^{\prime}_{j}r})) \geq C_{0}^{-1}e^{-n^{\prime}_{j}(\underline{h}^{r}_{\mu}+\epsilon)}.
	\end{equation}
The reason why the above two inequalities hold is that the definition of $h_{\mu}^{r}(f)$ and $\underline{h}^{r}_{\mu}(f)$.	   

    By (\ref{1}), (\ref{6}), (\ref{7}) and Proposition \ref{3.1}, $\forall \epsilon>0$, there exist $C_{1}>1$, $\Lambda_{1}\subset \hat{M}$ with $\hat{\mu}(\Lambda_{1})>1-\epsilon/2$, and $n_{0}\geq1$ such that $\forall \hat{x}\in \Lambda_{1}$, $n\geq n_{0}$, we have

    \begin{equation}\label{8}
        C_{1}^{-1}e^{-(n+k_n)(h+\epsilon)}\leq\hat{\mu}(q_{n}(\hat{x}))\leq C_{1}e^{-(n+k_n)(h-\epsilon)}.
    \end{equation}

\begin{equation}\label{9}
     C_{1}^{-1}e^{-(n+k_n)(h+\epsilon)}\leq\hat{\mu}^{u}_{\hat{x}}(q_{n}(\hat{x}))\leq C_{1}e^{-(n+k_n)(h-\epsilon)},
\end{equation}

\begin{equation}\label{10}
    C_{1}^{-1}e^{-n(h_{\hat{\mu}_{\hat{x}}^{u}}^{r}+\epsilon)}\leq\hat{\mu}^{u}_{\hat{x}}(\pi^{-1}B_{n}(x,e^{-nr}))\leq  C_{1}e^{-n(h_{\hat{\mu}^{u}_{\hat{x}}}^{r}-\epsilon)} .
\end{equation}
Let $\Lambda_{2}=\Lambda_{1}\cap \pi^{-1}\Gamma$, then $\hat{\mu}(\Lambda_{2})>1-\epsilon$.

Let $\hat{\mu}^{u}$ be the induced measure on the factor space of $\hat{M}$ with respect to the $\zeta^{u}$. Then for each  Borel set $A\subset \hat{M}$,
\begin{center}
    $\hat{\mu}(A)=\int \hat{\mu}_{D}(A)d\hat{\mu}^{u}(D)$.
\end{center}
Put $\mathcal{A}=\{D\in \zeta^{u}:\hat{\mu}_{D}(\Lambda_{2})>1-\sqrt{\epsilon}\}$, then
\begin{center}
    $\hat{\mu}(\Lambda_{2})=\int \hat{\mu}_{D}(\Lambda_{2})d\hat{\mu}^{u}(D)\leq 1-\sqrt{\epsilon}+\epsilon\hat{\mu}^{u}(\mathcal{A})$.
\end{center}
Thus, $\hat{\mu}^{u}(\mathcal{A})\geq 1-\sqrt{\epsilon}$. $\forall D\in\mathcal{A}$, let $\mu_{D}=\pi\hat{\mu}_{D}$, then $\mu_{D}$ is a Borel probability measure defined on M with $\mu_{D}(\pi\Lambda_{2})>1-\sqrt{\epsilon}$.Take 
\begin{center}
    $K_{D}=\{y\in M:\hat{\mu}_{D\cap\pi^{-1}y}(\Lambda_{2})\geq \frac{1}{2}\}$.
\end{center}
Thus, $\mu_{D}(K_{D})\geq1-2\sqrt{\epsilon}$.Then 
\begin{equation}
    \hat{\mu}_D(\Lambda_{2}\cap \pi^{-1}B_{n}(y,e^{-nr}))\geq \frac{1}{2}\mu_{D}(K_D\cap B_{n}(y,e^{-nr})).
\end{equation}
Hence, by \cite{ovadia2023neutralized}, $\exists n(D)$ and $K^{\prime}_{D}\subset K_{D}$ with $\mu_{D}(K^{\prime}_{D})>1-3\sqrt{\epsilon}$ such that $\forall y\in K_D^{\prime}$,

\begin{equation}\label{43}
    \mu_{D}(K_{D}\cap B_{n}(y,e^{-nr}))\geq e^{-n\epsilon}\mu_{D}(B_{n}(y,e^{-nr})).
\end{equation}

Let $N$ is a large enough number such that
\begin{center}
    $\mathcal{N}=\{D\in\mathcal{A}:n(D)\leq N\}$
\end{center}
with $\hat{\mu}^{u}(\mathcal{N})>1-2\sqrt{\epsilon}$.
Thus, if $D\in\mathcal{N}$, $y\in K_{D}^{\prime}\cap\pi(\Lambda_{2}\cap D)$, by (\ref{10}) and (\ref{43}), for each $n\geq N$ we have
\begin{equation}
    \hat{\mu}_{D}(\Lambda_{2}\cap\pi^{-1}B_{n}(y,e^{-nr}))\geq \frac{1}{2C_{1}}e^{-n(h^{r}_{\hat{\mu}_{D}}+2\epsilon)}.
\end{equation}
Define
\begin{center}
    $\Lambda_{3}=\{\hat{x}\in\hat{M}:\hat{\mu}^{u}_{\hat{x}}(\Lambda_{2}\cap\pi^{-1}B_{n}(x,e^{-nr}))\geq \frac{1}{2C_{1}}e^{-n(h^{r}_{\hat{\mu}^{u}_{\hat{x}}}+2\epsilon)}n\geq N\}$.
\end{center}
Let$\Lambda_{4}=\Lambda_{2}\cap\Lambda_{3}$, then for each $D\in \mathcal{N}$,  $\pi^{-1}K^{\prime}_{D}\cap(\Lambda_{2}\cap D)\subset\Lambda_{3}$.Hence
\begin{align*}
\hat{\mu}(\Lambda_{3})&\geq\int_{\mathcal{N}}\hat{\mu}_{D}(\Lambda_{3})d\hat{\mu}^{u}(D)\\
&\geq\int_{\mathcal{N}}\hat{\mu}_{D}(\pi^{-1}K^{\prime}_{D}\cap(\Lambda_{2}\cap D))d\hat{\mu}^{u}(D)\\
&\geq(1-4\sqrt{\epsilon})(1-2\sqrt{\epsilon})\\
&\geq1-6\sqrt{\epsilon}.
\end{align*}

Then $\hat{\mu}(\Lambda_{4})>1-7\sqrt{\epsilon}$.

Now we firstly prove $h_{\mu}^{r}\leq\underline{h}_{\hat{\mu}^{u}_{\hat{x}}}^{r}$. Given $\hat{x}\in\Lambda_{4}$, $n\geq N$. Define $N(n,A)$ be the number of the atom of $q_{n}$ that intersecting a Borel set $A\subset\hat{M}$. We consider $N(n,\pi^{-1}B_{n}(x,e^{-nr})\cap\Lambda_{2})$ and $N(n,\pi^{-1}B_{n}(x,e^{-nr})\cap\Lambda_{2}\cap\zeta^{u}(\hat{x}))$. 

If $q_{n}(\hat{y})\cap\pi^{-1}B_{n}(x,e^{-nr})\cap\Lambda_{2} \neq \emptyset$, then $q_{n}(\hat{y})\subset\pi^{-1}B_{n}(x,2e^{-nr})$. By (\ref{6}),

\begin{align}\label{11}
     N(n,\pi^{-1}B_{n}(x,e^{-nr})\cap\Lambda_{2})&\leq \frac{\hat{\mu}(\pi^{-1}B_{n}(x,2e^{-nr}))}{min\{\hat{\mu}(q_{n}(\hat{y})):\hat{y}\in \pi^{-1}B_{n}(x,e^{-nr})\cap\Lambda_{2}\}}\\
     &\leq C_0C_{1}e^{-n(h^{r}_{\mu}-\epsilon)+(n+k_n)(h+\epsilon)}.
\end{align}

When $\hat{z}\in q_{n}(\hat{y})\cap\Lambda_{2}\cap\pi^{-1}B_{n}(x,e^{-nr})\cap\zeta^{u}(\hat{x})$, then $\hat{\mu}^u_{\hat{x}}(q_{n}(\hat{y}))=\hat{\mu}^u_{\hat{z}}(q_{n}(\hat{x}))$. Hence, according to Lemma \ref{lem3.2},
\begin{align}\label{12}
    N(n,\Lambda_{2}\cap\pi^{-1}B_{n}(x,e^{-nr})\cap\zeta^{u}(\hat{x}))&\geq \frac{\hat{\mu}^{u}_{\hat{x}}(\pi^{-1}B_{n}(x,e^{-nr})\cap\Lambda_{2})}{max\{\hat{\mu}^u_{\hat{x}}(q_{n}(\hat{y})):\hat{y}\in\Lambda_{2}\cap\pi^{-1}B_{n}(x,e^{-nr})\cap\zeta^{u}(\hat{x})\}}\\
    &\geq \frac{1}{2C_{1}^{2}}e^{-n(\underline{h}_{\hat{\mu}^{u}_{\hat{x}}}^{r}+2\epsilon)+(n+k_n)(h-\epsilon)}.
\end{align}

Together with (\ref{11}), (\ref{12}) and let $\epsilon\rightarrow0$, we have
\begin{equation}\label{13}
    \underline{h}_{\hat{\mu}^{u}_{\hat{x}}}^{r}\geq h_{\mu}^{r}.
\end{equation}

    Now we show $h_{\hat{\mu}_{\hat{x}}^{u}}^{r}\leq \underline{h}_{\mu}^{r}$.

    Define $J=\{x\in M:\hat{\mu}_{\pi^{-1}x}(\Lambda_{2})\geq\frac{1}{2}\}$.  Then, by the construction of $\Lambda_2$, we have $\mu(J)>1-2\epsilon$. Hence
    \begin{align*}
        \hat{\mu}(\Lambda_{2}\cap\pi^{-1}B_{n}(x,e^{-nr}))&=\int_{B_{n}(x,e^{-nr})}\hat{\mu}_{\pi^{-1}y}(\Lambda_{2})d\mu\\
        &\geq \frac{1}{2}\mu(J\cap B_{n}(x,e^{-nr}))
    \end{align*}
    According to \cite{ovadia2023neutralized} , there exist $N_{1}>1$  and $J_{1}\subset J$ with$\mu(J_{1})>1-3\epsilon$ such that for each $x\in J_1$ and $n\geq N_{1}$, 
    \begin{center}
        $\mu(J\cap B_{n}(x,e^{-nr}))\geq e^{-n\epsilon}\mu(B_{n}(x,e^{-nr}))$.
    \end{center}
Put $\Lambda_{5}=\Lambda_{2}\cap \pi^{-1}J_{1}$, then $\hat{\Lambda_{5}}>1-4\epsilon$. For a given $\hat{x}\in\Lambda_{5}$ , and n is large enough,
\begin{equation}\label{14}
    \hat{\mu}(\pi^{-1}B_{n}(x,e^{-nr})\cap\Lambda_{2})\geq \frac{1}{2C_{0}}e^{-n(\underline{h}_{\mu}^{r}+2\epsilon)}.
\end{equation}

On the other hand, by (\ref{10}), we have
\begin{align*}
max\{\hat{\mu}^{u}_{\hat{y}}(\pi^{-1}B_{n}(x,e^{-nr})\cap\Lambda_{2});\hat{y}\in\pi^{-1}B_{n}(x,e^{-nr})\cap\Lambda_{2}\}&\leq max\{\hat{\mu}^{u}_{\hat{y}}(\pi^{-1}B_{n}(x,2e^{-nr})):\hat{y}\in\Lambda_{2}\}\\  
&\leq C_{1}e^{-(n-k)(h^{r}_{\hat{\mu}^{u}_{\hat{x}}}-\epsilon)},
\end{align*}
where $k=\lfloor\frac{\log2}{r}\rfloor+1$.
Therefore, 
\begin{equation}\label{15}
    \hat{\mu}(\pi^{-1}B_{n}(x,e^{-nr})\cap\Lambda_{2})=\int\hat{\mu}^{u}_{\hat{y}}(\pi^{-1}B_{n}(x,e^{-nr})\cap\Lambda_{2})d\hat{\mu}(\hat{y})\leq C_{1}e^{-(n-k)(h^{r}_{\hat{\mu}_{\hat{x}}^{u}}-\epsilon)}.
\end{equation}
By (\ref{14}), (\ref{15}), and let $\epsilon \rightarrow0$, we have $h_{\hat{\mu}^{u}_{\hat{x}}}^{r}\leq \underline{h}_{\mu}^{r}$.
Then, combine with (\ref{13}) and (\ref{15}), we have proved $h_{\hat{\mu}^{u}_{\hat{x}}}^{r}=h_{\mu}^{r}$.
\end{proof}

\begin{proof}[Proof of Theorem 1.1]
 Give $ r>0$, for $\hat
{\mu}$-a.e. $\hat{x}$, by Proposition \ref{3.1} , Proposition \ref{3.2} and (\ref{2}), (\ref{3}), we have
\begin{center}
    $h_{\mu}^{r}(f)=h_{\hat{\mu}^{u}_{\hat{x}}}^{r}(\hat{f})=h_{\hat{
    \mu}}(\hat{f})+r\delta^{u}(\hat{x})=h_{\mu}(f)+rd_{\mu}$
\end{center}
	
\end{proof}	
\medskip
\subsection{The case of nonergodic measure}\label{section3.2}

We now prove our argument in the case when $\mu$ is not ergodic.
If $\mu$ is an invariant measure, notice $\forall \gamma>0$, $\exists\Gamma^{\prime}\subset \hat{M}$ with $\hat{\mu}(\Gamma^{\prime})>1-\gamma$, such that for any $\hat{x}\in\Gamma^{\prime}$,  (\ref{4})-(\ref{10}) hold if $h_{\mu}^{r}(f)$, $h_{\mu}(f)$ and $d_{\mu}$ are replaced by $h_{\mu}^{r}(f,x)$,  $h_{\mu}(f,x)$ and $d_{\mu}(x)$.
 
 For each $\eta>0$, define
 \begin{center}
     $\Gamma_{x}=\{y\in M: |h^{r}_{\mu}(f,x)- h^{r}_{\mu}(f,y)|<\eta,  |h_{\mu}(f,x)- h_{\mu}(f,y)|<\eta, |d_{\mu}(x)-d_{\mu}(y)|<\eta\}$.
 \end{center}
The collection of these sets cover $\pi(\Gamma^{\prime})$. Put $\{\Gamma^{i}\}_{i\in\mathbb{N}}$ be a countable subcovering of $\pi(\Gamma^{\prime})$. Let $\mu^{i}$ be the conditional measure generated by $\Gamma^{i}$. Since  (\ref{4})-(\ref{10}) hold, put $\hat{\mu}^i\circ\pi^{-1}=\mu^i$, we can define condition measure $\hat{\mu}^{i,u}_{\hat{x}}$.  Applying Lemma \ref{lem3.2} , for $\hat{\mu}$-a.e.$\hat{x}\in\pi^{-1}\Gamma^i$,
\begin{align*}
    h^r_{\hat{\mu}^{i,u}_{\hat{x}}}(\hat{f},\hat{x})=&\limsup\limits_{n\rightarrow\infty}-\frac{1}{n}\log\hat{\mu}^{i,u}_{\hat{x}}(\tilde{B}^u_n(\hat{x},e^{-nr}))\\
    &=\limsup\limits_{n\rightarrow\infty}-\frac{1}{n}\log\hat{\mu}^{u}_{\hat{x}}(\tilde{B}^u_n(\hat{x},e^{-nr})\cap\pi^{-1}\Gamma^i)+\limsup\limits_{n\rightarrow\infty}-\frac{1}{n}\log\hat{\mu}^{u}_{\hat{x}}(\pi^{-1}\Gamma^i)\\
    &=\limsup\limits_{n\rightarrow\infty}-\frac{1}{n}\log\hat{\mu}^{u}_{\hat{x}}(\tilde{B}^u_n(\hat{x},e^{-nr}))=h^r_{\hat{\mu}^{u}_{\hat{x}}}(\hat{f},\hat{x})
\end{align*}

By proposition \ref{3.2}, for $\mu$-a.e.$x\in M$, 
\begin{equation}\label{61}
    h^{r}_{\mu^i}(f,x)=h^r_{\mu}(f,x).
\end{equation}
Similarly, we have 
\begin{equation}\label{59}
    \underline{h}^{r}_{\mu^i}(f,x)=\underline{h}^r_{\mu}(f,x), h_{\mu^i}(f,x)=h_{\mu}(f,x), d_{\mu^i}(x)=d_{\mu}(x).
\end{equation}
 for $\mu$-a.e.$x\in M$.

Since entropy and dimension are approximately constant in  $\Gamma^i$, we can apply the proof of the ergodic case to the $\mu^i$. Then combined with (\ref{61}) and (\ref{59}), we finished the non-ergodic case.

\section{general non-degenerate endomorphism}\label{section4}
In this section , we assume $f:M\rightarrow M$ be a general non-degenerate endomorphism and $\mu$ be a $f$- invariant hyperbolic measure. Since $\mu$ is hyperbolic, for $\mu$-a.e. $x\in M$ , $\lambda_{i}(x)\neq 0$ $(1\leq i\leq r(x))$. Hence, we can define unstable foliation $\tilde{W}^{u}(\hat{x})$ , unstable manifold $W^{u}(\hat{x})$ and stable manifold $W^{s}(x)$ by (\ref{16})-(\ref{18}).

\subsection{The case of ergodic measure}\label{section 4.1}
Firstly, we assume $\mu$ is ergodic. Hence $\hat{\mu}$ is also ergodic. Put $\lambda^{s}$ be the maximum negative Lyapunov exponent , $\lambda_{u}$ the minimum positive Lyapunov exponent.

Let $\zeta^{u}$ be a measure partition of M subordinate to $W^{u}$-manifold with $\zeta^{u}>\hat{f}\zeta^{u}$, and $\zeta^{s}$ be a measure partition of M subordinate to $W^{s}$-manifold with $\zeta^{s}>f^{-1}\zeta^{s}$. Define $\tilde{\zeta}^{s}=\pi^{-1}\zeta^{s}$ be the lift of $\zeta^{s}$ to $(\hat{M},\hat{f},\hat{\mu})$. We denote by $\hat{\mu}^{s}_{\hat{x}}$ and $\hat{\mu}_{\hat{x}}^{u}$ the conditional measures of $\hat{\mu}$ with respect to $\tilde{\zeta}^{s}$ and $\zeta^{u}$ respectively. Similarly , we denote $\mu^{s}_{x}$ the conditional measure of $\mu$ with respect with $\zeta^{s}$. 

L. shu  \cite{shu2010dimension} constructed a special measurable partition  $\mathcal{P}$ of $\hat{M}$ With $H_{\hat{\mu}}(\mathcal{P})<\infty$, and satisfying following properties. See the Appendix \ref{appendixA} for details. 

For each $\epsilon>0$, there exist $\Gamma_{1}\subset \hat{M}$ with $\hat{\mu}(\Gamma_{1})>1-\epsilon^{4}$, $n_{1}\geq 1$ and $C>1$
 such that $\forall \hat{x}\in \Gamma_{1}$ and $n\geq n_{1}$, 
 \begin{description}
     \item[(a)] for any $k,l\geq 1$, we have
     \begin{equation}\label{19}
             C^{-1}e^{-(k+l)(h+\epsilon)}\leq\hat{\mu}(\mathcal{P}^{k}_{l}(\hat{x})) \leq Ce^{-(k+l)(h-\epsilon)},
     \end{equation}
     \begin{equation}\label{48}
             C^{-1}e^{-k(h+\epsilon)}\leq\hat{\mu}(\mathcal{P}^{k}_{0}(\hat{x})) \leq Ce^{-k(h-\epsilon)},
     \end{equation}
      \begin{equation}\label{49}
             C^{-1}e^{-l(h+\epsilon)}\leq\hat{\mu}(\mathcal{P}^{0}_{l}(\hat{x})) \leq Ce^{-l(h-\epsilon)},
     \end{equation}
         \begin{equation}\label{20}
             C^{-1}e^{-k(h+\epsilon)}\leq\hat{\mu}^{u}_{\hat{x}}(\mathcal{P}^{k}_{l}(\hat{x})) \leq Ce^{-k(h-\epsilon)},
         \end{equation}
    \begin{equation}\label{21}
        C^{-1}e^{-l(h+\epsilon)}\leq\hat{\mu}^{s}_{\hat{x}}(\mathcal{P}^{k}_{l}(\hat{x})) \leq Ce^{-l(h-\epsilon)},
    \end{equation}\label{46}
    \begin{equation}
     C^{-1}e^{-k(h+\epsilon)}\leq\hat{\mu}^{u}_{\hat{x}}(\mathcal{P}^{k}_{0}(\hat{x})) \leq Ce^{-k(h-\epsilon)},
    \end{equation}
    \begin{equation}\label{47}
        C^{-1}e^{-l(h+\epsilon)}\leq\hat{\mu}^{s}_{\hat{x}}(\mathcal{P}^{0}_{l}(\hat{x})) \leq Ce^{-l(h-\epsilon)}.
    \end{equation}
    \item[(b)] Take $a$ be the integer part of $4 \max\{\lambda_{u}, -\lambda_{s}, 1\}]$, and $\chi$ be the integer part of $\max\{\lambda^{u}+1, -\lambda_{s}+1\}$,
    \begin{equation}
    \pi(\mathcal{P}^{an(r+\chi)}_{anr}(\hat{x}))\subset B_{n}(x,e^{-nr}),    
    \end{equation}
    \begin{equation}
        \mathcal{P}^{an(r+\chi)}_{0}(\hat{x})\cap\zeta^{u}(\hat{x})\subset \tilde{B}^{u}_{n}(\hat{x},e^{-nr})\subset\zeta^{u}(\hat{x}),
    \end{equation}
    \begin{equation}\label{41}
        \mathcal{P}^{0}_{anr}(\hat{x})\cap\tilde{\zeta}^{s}(\hat{x})\subset\pi^{-1}B^{s}(x,e^{-nr})\subset\tilde{\zeta}^{s}(\hat{x}),
    \end{equation}
    \item[(c)]
    \begin{equation}\label{29}
        C^{-1}e^{-nr(d^{s}+\epsilon)}\leq\mu^{s}_{x}(B^{s}(x,e^{-nr}))\leq Ce^{-nr(d^{s}-\epsilon)}
    \end{equation}
    \begin{equation}\label{30}
        C^{-1}e^{-n(h+r\delta^{u}+\epsilon)}\leq\hat{\mu}^{u}_{\hat{x}}(\tilde{B}_{n}^{u}(\hat{x},e^{-nr}))\leq Ce^{-n(h+r\delta^{u}-\epsilon)}
    \end{equation}
    \item[(d)] There exists a constant $c_s\in(0,1]$ independent $n$ and $x$, such that for every $x\in\Gamma_1$ and all sufficiently $n$, 
    \begin{equation}\label{26}
        B^s(x,c_se^{-nr})\subset B_n(x,e^{-nr})\cap\zeta^{s}(x)\subset B^s(x,e^{-nr}),
    \end{equation}
   \begin{equation}\label{27}
       \pi^{-1}B_{n}(x,e^{-nr})\cap\zeta^{u}(\hat{x})\subset\tilde{B}^{u}_{n}(\hat{x},2e^{-nr})\subset\pi^{-1}B_{n}(x,2e^{-nr})\cap\zeta^{u}(\hat{x}).
   \end{equation}
 \end{description}
\begin{rem}
    The reason why (a) holds is the SMB theorem;  (b) and (\ref{27}) due to the construction of $\mathcal{P}$ ; According to the existence of stable pointwise dimension and  Proposition \ref{3.1}, we can get (c).

    Indeed, the second inclusion in (\ref{26}) follows immediately from the definition of Bowen ball. By the contraction on the stable direction, there exists $C_s>1$ such that $\forall y\in\zeta^s(x)$, $j\geq0$,
    \begin{center}
        $d(f^{j}x,f^{j}y)\leq C_{s}d(x,y)$.
    \end{center}
Taking $c_s=C^{-1}_s$, if $y\in B^{s}(x,c_se^{-nr})$, then
\begin{center}
    $d(f^{j}x,f^{j}y)<e^{-nr}$, $0\leq j<n$.
\end{center}
    Thus, $y\in B_{n}(x,e^{-nr})$. 
\end{rem}

Next, we define Pesin block on inverse limit space. Given $r>0$,  let $\mu$ be hyperbolic ergodic measure, $\lambda_1>\cdots>\lambda_l$ be Lyapunov exponent for $\hat{\mu}$.
Fix $\delta>0$ sufficient small such that $0<\delta<\frac{1}{100}\min\left\{\lambda^u,-\lambda^s,r\right\}$.

For any $\hat{x}\in\hat{\Lambda}$, there exsits a sequence of norms $\left\{\parallel\cdot\parallel_{\hat{x},n}\right\}_{n=-\infty}^{+\infty}$ such that 
\begin{description}
    \item[(1)] For each $ 1\leq i\leq l$, $n,l\in\mathbb{Z}$, and $v\in E_i(\hat{f}^n\hat{x})$,
    \begin{center}
        $e^{l\lambda_i-|l|\delta}\parallel v\parallel_{\hat{x},n}\leq\parallel T_{\hat{f}^n\hat{x}}f^lv\parallel_{\hat{x},n+1}\leq e^{l\lambda_i+|l|\delta}\parallel v\parallel_{\hat{x},n}$
    \end{center}

\item[(2)] $\forall v\in T_{x_n}M$, 
\begin{center}
    $\frac{1}{\sqrt{d}}\parallel v\parallel\leq\parallel v\parallel_{\hat{x},n}\leq A(\hat{x},\delta)e^{\delta\frac{|n|}{2}}\parallel v\parallel$ .
\end{center}
where $d=\dim M$, $A(\hat{x},\delta)$ satisfies  $\forall n\in\mathbb{Z},\hat{x}\in\hat{\Lambda}$
\begin{center}
    $A(\hat{f}^n\hat{x},\delta)\leq e^{\delta\frac{|n|}{2}}A(\hat{x},\delta)$.
\end{center}

\end{description}

In particular, for all $v\in E^i(\hat{x})$
\begin{center}
    $e^{\lambda_i-\epsilon}\parallel v\parallel_{\hat{x},0}\leq \parallel D_xf(v)\parallel_{\hat{x},1}\leq e^{\lambda_i+\epsilon}\parallel v\parallel_{\hat{x},0}$;
\end{center}
\begin{center}
     $e^{-\lambda_i-\delta}\parallel v\parallel_{\hat{x},0}\leq \parallel D_xf^{-1}(v)\parallel_{\hat{x},-1}\leq e^{-\lambda_i+\delta}\parallel v\parallel_{\hat{x},0}$.
\end{center}

For any $k\geq1$, define Pesin block by
\begin{center}
    $\hat{\Lambda}(k,\delta)=\left\{\hat{x}\in\hat{\Lambda}:A(\hat{x},\delta)\leq e^{k\delta}\right\}$.
\end{center}
\cite{barreira2013introduction} show that 
\begin{center}
    $\hat{\Lambda}(1,\delta)\subset\hat{\Lambda}(2,\delta)\subset\cdots\subset\hat{\Lambda}(k,\delta)\subset\cdots$,
\end{center}
 and $\forall k\geq1$, $\hat{f}^{\pm1}\hat{\Lambda}(k,\delta)\subset\hat{\Lambda}(k+1,\delta)$, $\hat{\mu}(\hat{\Lambda}(k,\delta))\rightarrow1$ when $k\rightarrow\infty$. For more details, refer to \cite{cao2019dimension}.

In \cite{ovadia2023neutralized}, author prove the Besicovitch-Bowen covering lemma and Lebesgue-Bowen density lemma for the $C^{1+\alpha}$ diffeomorphism. Now we generalize these results to non-inverse case.

\begin{prop}\label{cover lem}
    Let $\hat{\Lambda}(k,\delta)$ be a Pesin block. For each $\hat{x}\in\hat{\Lambda}(k,\delta)$, let $B(\hat{x})$ be the Lyapunov chart for $\hat{x}$. Let $A\subset\pi\hat{\Lambda}(k,\delta)\cap B(\hat{x})$ be a measurable subset. Then $A$ can be covered by  $B_n(\cdot,e^{-nr})$ of points in A with multiplicity bounded by $e^{3dn\delta}$, where n large engouh and $r\geq2\delta$.
\end{prop}

\begin{proof}
    Put $n\in\mathbb{N}$ large enough such that $e^{-nr}$ is smaller than the Lyapunov chart size for $\hat{\Lambda}(k,\delta)$.
Set $A_1=A$, and choose $x_1\in A_1$. $\forall i>1$, let $A_{i+1}=A\verb|\|\bigcup\limits_{j=1}^iB_n(x_j,e^{-nr})$ and choose $x_{i+1}\in A_{i+1}$. Then $\forall j\neq i$, $B_n(x_j,\frac{1}{3}e^{-nr})\cap B_n(x_i,\frac{1}{3}e^{-nr})=\emptyset$.

Indeed, if  $B_n(x_j,\frac{1}{3}e^{-nr})\cap B_n(x_i,\frac{1}{3}e^{-nr})\neq\emptyset$, $\forall i\leq n$, $d(f^ix_i,f^ix_j)\leq\frac{2}{3}e^{-nr}$, thus $x_j\in B_n(x_k,e^{-nr})$ which contradict to the choice of $\left\{x_i\right\}$.

According to \cite{ovadia2023neutralized}, for any $i\geq1$,
\begin{equation}\label{55}
     K^{-1}e^{-nL}e^{-d_srn}e^{-dn\delta}\leq VolB_n(x_i,\frac{1}{3}e^{-nr})\leq Ke^{-nL}e^{-d_srn}e^{dn\delta}.
\end{equation}
where $L=\sum\limits_{i:\lambda_i>0}\lambda_im_i$, $d_s=\sum\limits_{i:\lambda_i<0}m_i$, K is a constant depending on M,d.
Since $d<+\infty$, the selection process terminates after finitely many steps. Therefore the selected $B_n(\cdot,e^{-nr})$ cover A. Denote the number of cover by $N$. Next we estimates the multiplicity.

Fix $x_i$, and suppose $B_n(x_i,e^{-nr})\cap B_n(x_j,e^{-nr})\neq\emptyset$. We claim 
\begin{equation}\label{56}
    B_n(x_j,\frac{1}{3}e^{-nr})\subset B_n(x_i,3e^{-nr}).
\end{equation}
If $z\in B_n(x_j,\frac{1}{3}e^{-nr})$, put $y\in B_n(x_i,e^{-nr})\cap B_n(x_j,e^{-nr})$. $\forall 0\leq q\leq n-1$,
\begin{align*}
    d(f^qz,f^qx_i)\leq d(f^qz,f^qx_j)+d(f^qx_j,f^qy)+d(f^qy,f^qx_i)<\frac{1}{3}e^{-nr}+2e^{-nr}<3e^{-nr}
\end{align*}
Since $B_n(x_j,\frac{1}{3}e^{-nr})$ are mutually disjoint. By (\ref{55}), (\ref{56})
\begin{equation}\label{64}
    J(i)=\#\left\{j:B_n(x_j,e^{-nr})\cap B_n(x_i,e^{-nr})\neq\emptyset\right\}\leq\frac{\max\limits_{i\leq N}VolB_n(x_i,3e^{-nr})}{\min\limits_{j\leq N}VolB_n(x_j,\frac{1}{3}e^{-nr})}\leq K^23^{2d}e^{2dn\delta}.
\end{equation}

For all $z\in\bigcup\limits_{p=1}^{N}B_n(x_p,e^{-nr})$ and there is some $i\in\left\{1,\cdots,N\right\}$ such that $z\in B_n(x_i,e^{-nr})$. We define
\begin{center}
    $I(z)=\left\{p\in\left\{1,\cdots,N\right\}:z\in B_n(x_p,e^{-nr})\right\}$.
\end{center}
For each $j\in I(z)$, then $z\in B_n(x_j,e^{-nr})\cap B_n(x_i,e^{-nr})$. Thus, 
\begin{equation}\label{63}
   I(z)\subset  \left\{j:B_n(x_j,e^{-nr})\cap B_n(x_i,e^{-nr})\neq\emptyset\right\}
\end{equation}
Thus by  (\ref{64}) (\ref{63}),
\begin{center}
    $\#I(z)\leq J(i)\leq K^23^{2d}e^{2dn\delta}$
\end{center}
Due to the arbitrariness of z, 
\begin{center}
    $\sup\limits_{z\in A}I(z)\leq K^23^{2d}e^{2dn\delta}$.
\end{center}
Let n large enough such that $K^23^{2d}e^{2dn\delta}\leq e^{3dn\delta}$. Therefore, $A$ can be covered by  $B_n(\cdot,e^{-nr})$ of points in A with multiplicity bounded by $e^{3dn\delta}$, we have proved this proposition.

\end{proof}

\begin{prop}\label{density lem}
    Let $f:M\rightarrow m$ be $C^{2}$ non-degenerate endomorphism and $\mu$ is ergodic hyperbolic measure. Given $r>0$ satisfies the condition of Proposition \ref{cover lem}, and a measurable $A\subset M$ with $\mu(A)>0$. Then for $\mu$-a.e.$x\in A$,
    \begin{center}
        $\lim\limits_{n\rightarrow\infty}-\frac{1}{n}\log\frac{\mu(B_n(x,e^{-nr})\cap A)}{\mu(B_n(x,e^{-nr})}=0$.
    \end{center}
\end{prop}
\begin{proof}
    
   It is enough to prove that $\limsup$ is 0.
   Suppose otherwise. Then $\exists\lambda>0$, $A_0\subset A$ with $\mu(A_0)>0$ such that
   \begin{center}
        $\limsup\limits_{n\rightarrow\infty}-\frac{1}{n}\log\frac{\mu(B_n(x,e^{-nr})\cap A)}{\mu(B_n(x,e^{-nr})}\geq\frac{7}{8}\lambda$.
   \end{center}
We consider $\hat{\Lambda}(\delta)=\bigcup\limits_{k\in\mathbb{Z}^+}\hat{\Lambda}(k,\delta)$. Then we choose $A_1\subset A_0\cap\pi\hat{\Lambda}(\delta)$ with $\mu(A_1)>0$.
Put $\bar{N}\geq1$ large and $x\in A_1$, we define
\begin{center}
    $n^N_x=\left\{n\geq \bar{N}:-\frac{1}{n}\log\frac{\mu(B_n(x,e^{-nr})\cap A)}{\mu(B_n(x,e^{-nr})}\geq\frac{6\lambda}{8}\right\}$.
\end{center}
For each $n\geq\bar{N}$, let $A^1_n=\left\{x\in A_1:n^N_x=n\right\}$. Hence, $A_1=\bigcup\limits_{n\geq\bar{N}} A_1^n$.

Since $\forall x\in A_1^n$, we have 
\begin{equation}\label{57}
    \mu(B_n(x,e^{-nr})\cap A)\leq e^{-\frac{6n\lambda}{8}}\mu(B_n(x,e^{-nr})),
\end{equation}
by Proposition \ref{cover lem}, when $n$ is large enough, we can choose a finite subset $\mathcal{C}_n\subset A_1^n$ such that $\bigcup\limits_{x\in\mathcal{C}_n}B_n(x,e^{-nr})\supset A_1^n$, and the multiplicity at most 
\begin{equation}\label{58}
   e^{3dn\delta}\leq e^{3dn\frac{r}{2}}\leq e^{\frac{n\lambda}{8}}. 
\end{equation}
(For the inequality to hold here, it suffices for letting $0<r<\frac{1}{3d}\frac{\lambda}{4}$ and $\delta<\frac{r}{2}$).

    Then, by (\ref{57}), (\ref{58})
    \begin{align*}
        \mu(A_1^n)&\leq\sum\limits_{x\in\mathcal{C}_n}\mu(B_n(x,e^{-nr})\cap A_1^n)\leq \sum\limits_{x\in\mathcal{C}_n}\mu(B_n(x,e^{-nr})\cap A)\\
        &\leq\sum\limits_{x\in\mathcal{C}_n}\mu(B_n(x,e^{-nr}))e^{-\frac{6}{8}n\lambda}\leq e^{-\frac{6}{8}n\lambda}e^{\frac{n}{8}\lambda}\\
        &=e^{-\frac{5}{8}n\lambda}.
    \end{align*}

Hence, 
\begin{align*}
    \mu(A_1)=&\sum\limits_{n\geq\bar{N}}\mu(A^n_1)\leq \sum\limits_{n\geq\bar{N}}e^{-\frac{5}{8}n\lambda}\\
    &\leq e^{-\frac{5}{8}\bar{N}\lambda}\sum\limits_{n\geq0}e^{-\frac{5}{8}n\lambda}
\end{align*}
   When $\bar{N}\rightarrow\infty$, the above inequality tends to 0. Contradiction. Thus we finished the proof. 
   \end{proof}

Then, we  can prove the following proposition.

\begin{prop}\label{4.2}
    There exist $\Gamma_{2}\subset\Gamma_{1}$ with $\hat{\mu}(\Gamma_{2})>1-20\epsilon$ and $n_{2}\geq1$ such that for each $\hat{x}\in\Gamma_{2}$, $n\geq n_{2}$, we have
    \begin{description}
        \item[(e)]
        \begin{equation}\label{34}
            \hat{\mu}(\pi^{-1}B_{n}(x,e^{-nr})\cap\mathcal{P}(\hat{x})\cap\Gamma_{1})\geq e^{-n\epsilon}\mu(B_{n}(x,e^{-nr}));
        \end{equation}
         \begin{equation}\label{35}
            \hat{\mu}^{s}_{\hat{x}}(\pi^{-1}B^{s}(x,e^{-nr})\cap\mathcal{P}(\hat{x})\cap\Gamma_{1})\geq \frac{1}{2C}\mu^{s}_{x}(B^{s}(x,e^{-nr}));
        \end{equation}
         \begin{equation}\label{36}
            \hat{\mu}^{u}_{\hat{x}}(\tilde{B}^{u}_{n}(\hat{x},e^{-nr})\cap\mathcal{P}(\hat{x})\cap\Gamma_{1})\geq e^{-n\epsilon}\hat{\mu}^{u}_{\hat{x}}(\tilde{B}^{u}_{n}(\hat{x},e^{-nr})).
        \end{equation}
    \end{description}
    
\end{prop}

\begin{proof}
    Given a large enough $m_{1}\geq1$, define
    \begin{center}
        $G=\{\hat{x}:\hat{\mu}^{s}_{\hat{x}}(\pi^{-1}B^s(x,e^{-nr})\cap\Gamma_{1})\geq\frac{1}{4}\mu^{s}_{x}B^{s}(x,e^{-nr}),\forall n\geq m_{1}\}$.
    \end{center}
Now we show $\hat{\mu}(G)>1-12\epsilon$. Let $\{\hat{\mu}^{\hat{F}}:\hat{F}\in\tilde{\zeta}^{s}\}$ be a canonical system of conditional measures of $\hat{\mu}$ with respect to $\tilde{\zeta}^{s}$. Put $\hat{\mu}^{s}$ be the induced measure on the $\hat{M}$ with respect to $\tilde{\zeta}^{s}$. Put
\begin{center}
    $\mathcal{G}_{1}=\{\hat{F}\in\tilde{\zeta}^{s}:\hat{\mu}^{\hat{F}}(\Gamma_{1})\geq1-2\epsilon\}$. 
\end{center}
Then
\begin{center}
    $1-4\epsilon^{2}<1-\epsilon^{4}\leq\int\hat{\mu}^{\hat{F}}(\Gamma_{1})d\hat{\mu}^{s}\leq1-2\epsilon(1-\hat{\mu}^{s}(\mathcal{G}_{1}))$.
\end{center}
Hence, $\hat{\mu}^{s}(\mathcal{G}_{1})>1-2\epsilon$. For a given $\hat{F}\in\mathcal{G_{1}}$, we put
\begin{center}
    $K_{\hat{F}}=\{y\in M:\hat{\mu}^{\hat{F}\cap\pi^{-1}(y)}(\Gamma_{1})\geq\frac{1}{2}\}$.
\end{center}
Let $F=\pi(\hat{F})$, then $\mu^{F}(K_{\hat{F}})\geq1-4\epsilon$ and
\begin{center}
    $\hat{\mu}^{\hat{F}}(\pi^{-1}(B^{s}(x,e^{-nr}))\cap\Gamma_{1}\geq\frac{1}{2}\mu^{F}(B^{s}(x,e^{-nr}))\cap K_{\hat{F}})$.
\end{center}
According to Bowen-Lebesgue density lemma, $\exists \tilde{m}=\tilde{m}(\hat{F})$ and $K_{\hat{F}}^{\prime}$ with $\mu^{F}(K_{\hat{F}}^{\prime})>1-6\epsilon$ such that $\forall y\in K_{\hat{F}}^{\prime}$, $n\geq\tilde{m}$
\begin{center}
    $\mu^{F}(B^{s}(x,e^{-nr})\cap K_{\hat{F}})\geq\frac{1}{2}\mu^{F}(B^{s}(x,e^{-nr}))$
\end{center}
So we can find a function $\tilde{m}:\mathcal{G}_{1}\rightarrow \mathbb{Z}^{+}$ satisfies above formula. Let $m_{1}$ large enough such that set
\begin{center}
    $\mathcal{G}_{2}=\{\hat{F}\in\mathcal{G_{1}}:\hat{m}(\hat{F})\leq m_{1}\}$
\end{center}
satisfies $\hat{\mu}^{s}(\mathcal{G}_{2})>1-4\epsilon$. Thus, for each $\hat{F}\in\mathcal{G_{2}}$ and $y\in K_{\hat{F}}^{\prime}\cap\pi(G\cap\hat{F})$, we have $\forall n\geq m_{1}$,
\begin{center}
    $\hat{\mu}^{\hat{F}}(\pi^{-1}B^{s}y,e^{-nr})\cap\Gamma_{1})\geq\frac{1}{4}\mu^{F}(B^{s}(y,e^{-nr}))$
\end{center}
It implies that $\pi^{-1}(K^{\prime}_{\hat{F}})\cap\Gamma_{1}\cap\hat{F}\subset\mathcal{G}_{2}$. Therefore,
\begin{align*}
    \hat{\mu}(\mathcal{G}_{2})&\geq\int_{\mathcal{G}_{2}}\hat{\mu}^{\hat{F}}(\mathcal{G}_{2})d\hat{\mu}^{s}\\
&\geq\int_{\mathcal{G}_{2}}\hat{\mu}^{\hat{F}}(\pi^{-1}(K^{\prime}_{\hat{F}})\cap\Gamma_{1}\cap\hat{F})d\hat{\mu}^{s}\\
&\geq(1-8\epsilon)(1-4\epsilon)\\
&\geq1-12\epsilon.
\end{align*}

For the similar proof steps, by Proposition \ref{density lem}, for a given $m_{2}\geq1$ large enough, define
\begin{center}
    $G_{1}=\{\hat{x}:\hat{\mu}(\pi^{-1}B_{n}(x,e^{-nr})\cap\Gamma_{1})\geq e^{-n\epsilon}\mu(B_{n}(x,e^{-nr})):\forall n\geq m_{2}\}$.
\end{center}
Then we have $\hat{\mu}(G_{1})>1-\epsilon$.

Similarly, according to Lemma \ref{lem3.2}, let $m_{3}\geq1$ large enough, then set
\begin{center}
     $G_{2}=\{\hat{x}:\hat{\mu}^{u}_{\hat{x}}(\tilde{B}_{n}^{u}(\hat{x},e^{-nr})\cap\Gamma_{1})\geq e^{-n\epsilon}\hat{\mu}_{\hat{x}}^{u}(\tilde{B}^{u}_{n}(\hat{x},e^{-nr})):\forall n\geq m_{2}\}$
\end{center}
has measure $\hat{\mu}(G_{2})>1-\epsilon$.

Now put $\Gamma^{\prime}_2=\Gamma_{1}\cap G\cap G_{1}\cap G_{2}$, and $n_{2}=\max\{m_{1},m_{2},m_{3}\}$. Then $\hat{\mu}(\Gamma_{2})>1-14\epsilon$, and $\forall\hat{x}\in\Gamma_{2}$, $n\geq n_{2}$, we have
\[
            \hat{\mu}(\pi^{-1}B_{n}(x,e^{-nr})\cap\cap\Gamma_{1})\geq e^{-n\epsilon}\mu(B_{n}(x,e^{-nr}));
    \]
    \[
            \hat{\mu}^{s}_{\hat{x}}(\pi^{-1}B^{s}(x,e^{-nr})\cap\cap\Gamma_{1})\geq \frac{1}{4}\mu^{s}_{x}(B^{s}(x,e^{-nr}));
      \]
         \[
            \hat{\mu}^{u}_{\hat{x}}(\tilde{B}^{u}_{n}(\hat{x},e^{-nr})\cap\Gamma_{1})\geq e^{-n\epsilon}\hat{\mu}^{u}_{\hat{x}}(\tilde{B}^{u}_{n}(\hat{x},e^{-nr})).
     \]

Since \(P\) is a countable measurable partition, write \(P=\{P_j:j\geq1\}\). Let \(\{\hat\mu_{\pi^{-1}(y)}\}_{y\in M}\) be a system of conditional measures of \(\hat\mu\) with respect to the fibers of \(\pi\). For each \(j\geq1\), put $g_j(y)=\hat\mu_{\pi^{-1}(y)}(P_j\cap\Gamma_1)$.
By disintegration, we have
\begin{align*}
\hat\mu\left(
P_j\cap\Gamma_1
\cap\pi^{-1}\{y:g_j(y)=0\}
\right)=&\int_{\{y:g_j(y)=0\}}\hat{\mu}_{\pi^{-1}(y)}(P_j\cap\Gamma_1)d\mu(y)\\
&=\int_{\{y:g_j(y)=0\}}g_j(y)\,d\mu(y)=0.
\end{align*}
Since \(P\) is countable, it follows that
$\hat\mu_{\pi^{-1}(y)}(P(\hat x)\cap\Gamma_1)>0$
for \(\hat\mu\)-a.e. \(\hat x\in\Gamma_1\).

Enlarging the constant \(C\) in Section \ref{section 4.1} if necessary, we may assume that the set
\[
\tilde{\Gamma}=\big\{\hat x\in\Gamma_2':\ 
\hat\mu_{\pi^{-1}(y)}
(P(\hat x)\cap\Gamma_1)\\
\geq C^{-1}\big\}
\]
with $\hat\mu(\tilde{\Gamma})>1-15\epsilon$.

For each \(j\geq1\), put

\[
K_j=\{y\in M:g_j(y)\geq C^{-1}\}.
\]

For any \(\hat x\in\tilde{\Gamma}\), let \(j\) be such that \(P(\hat x)=P_j\). Then \(x\in K_j\).
Hence,
\[
\begin{aligned}
\hat\mu\left(
\pi^{-1}B_n(x,e^{-nr})
\cap P(\hat x)\cap\Gamma_1
\right)
&=\int_{B_n(x,e^{-nr})}g_j(y)\,d\mu(y)\\
&\geq C^{-1}
\mu(B_n(x,e^{-nr})\cap K_j).
\end{aligned}
\]

According to Proposition \ref{density lem}, for \(\mu\)-a.e. \(x\in K_j\) and all sufficiently large \(n\), we have
\[
\mu(B_n(x,e^{-nr})\cap K_j)
\geq e^{-n\epsilon/2}
\mu(B_n(x,e^{-nr})).
\]

Consequently, for \(\hat\mu\)-a.e. \(\hat x\in\tilde{\Gamma}\) and all sufficiently large \(n\),
\[
\begin{aligned}
&\hat\mu\left(
\pi^{-1}B_n(x,e^{-nr})
\cap P(\hat x)\cap\Gamma_1
\right)\\
&\geq C^{-1}e^{-n\epsilon/2}
\mu(B_n(x,e^{-nr}))\\
&\geq e^{-n\epsilon}
\mu(B_n(x,e^{-nr})).
\end{aligned}
\]

This proves (\ref{34}).
Similarly, we can prove (\ref{36}) holds for $\hat{\mu}$-a.e.$\hat{x}\in\tilde\Gamma$.

On the other hand, since \(\tilde\zeta^s=\pi^{-1}\zeta^s\), by the consistency of disintegrations, we have

\[
\begin{aligned}
&\hat\mu_{\hat x}^s\left(
\pi^{-1}B^s(x,e^{-nr})
\cap P(\hat x)\cap\Gamma_1
\right)\\
&=\int_{B^s(x,e^{-nr})}g_j(y)\,d\mu_x^s(y)\\
&\geq C^{-1}
\mu_x^s(B^s(x,e^{-nr})\cap K_j).
\end{aligned}
\]

By the Borel density lemma on stable manifolds, for \(\mu\)-a.e. \(x\in K_j\) and all sufficiently large \(n\), we have

\[
\mu_x^s(B^s(x,e^{-nr})\cap K_j)
\geq\frac12\mu_x^s(B^s(x,e^{-nr})).
\]

Therefore, for \(\hat\mu\)-a.e. \(\hat x\in\tilde{\Gamma}\) and all sufficiently large \(n\),

\[
\begin{aligned}
&\hat\mu_{\hat x}^s\left(
\pi^{-1}B^s(x,e^{-nr})
\cap P(\hat x)\cap\Gamma_1
\right)\\
&\qquad\geq\frac{1}{2C}
\mu_x^s(B^s(x,e^{-nr})).
\end{aligned}
\]

This proves (\ref{35}). Moreover, the same estimate holds with \(e^{-nr}\) replaced by \(c_se^{-nr}\), where \(c_s\) is the constant in (\ref{26}).

Since \(\hat\mu(\tilde{\Gamma})>1-15\epsilon\), by taking \(n_2\) sufficiently large, we can choose a measurable subset \(\Gamma_2\subset\tilde{\Gamma}\) with
$\hat\mu(\Gamma_2)>1-20\epsilon$
such that (\ref{34})–(\ref{36}) hold for every \(\hat x\in\Gamma_2\) and every \(n\geq n_2\).
This completes the proof. 
    
\end{proof}

Since $\Gamma_{2}\subset\Gamma_{1}$, it's clear that $\Gamma_{2}$ satisfies (a)-(e).

Following the argument in \cite{liu2006dimension} (see also \cite{shu2010dimension}), we can obtain the corresponding estimate for \(r\)-neutralized Bowen balls. The main ingredients are the zero conditional entropy of the past partition along unstable manifolds and a suitable covering estimate. In our setting, Proposition \ref{cover lem} provides a covering estimate whose exponential growth rate can be made arbitrarily small by choosing $\delta>0$ sufficiently small. Moreover, the injectivity of $\pi$ on unstable partition elements allows us to apply the covering argument to the projected unstable conditional measures. Hence, by (\ref{30}) and slightly shrinking \(\Gamma_2\) and increasing \(n_2\) if necessary, Borel-Cantelli arguments show that for every \(\hat x\in\Gamma_2\) and \(n\geq n_2\),
\begin{equation}\label{22}
    \hat\mu_{\hat x}^{u}
\left(
P_{anr}^{0}(\hat x)
\cap\tilde B_n^u(\hat x,e^{-nr})
\cap\Gamma_1
\right)
\geq e^{-n(h+r\delta^u+\epsilon)}.
\end{equation}
 This formula will be used in the following proof.

To prove Theorem \ref{1.2} , we need following theorem. This Theorem tells us that the measure $\hat{\mu}$ has a subexponential local product structure result.

\begin{thm}\label{4.3}
    Let $f:M\rightarrow M$ be a $C^{2}$ non-degerate endomorphism, and $\mu$ a hyperbolic $f$-invariant measure. Put $\hat{\mu}\circ\pi^{-1}=\mu$. Given $r>0$, there exist $t>0$ and $b>0$ such that for any $\epsilon>0$, there exist $\overline{\Gamma}\subset\hat{M}$ with $\hat{\mu}(\overline{\Gamma})>1-b\epsilon$, $N\geq1$, and $C^{\prime}>0$, then $\forall \hat{x}\in \overline{\Gamma}$ and $\forall n\geq N$,
    \begin{center}
        $\mu^{s}_{x}(B^{s}(x,e^{-nr}))\hat{\mu}^{u}_{\hat{x}}(\tilde{B}^{u}_{n}(\hat{x},e^{-nr}))\leq C^{\prime} \mu(B_{n}(x,4e^{-nr}))e^{tn\epsilon}$,
    \end{center}
    \begin{center}
        $\mu(B_{n}(x,e^{-nr}))\leq C^{\prime}\mu^{s}_{x}(B^{s}(x,4e^{-nr}))\hat{\mu}^{u}_{\hat{x}}(\tilde{B}^{u}_{\hat{x}}(\hat{x},4e^{-nr}))e^{tn\epsilon}$.
    \end{center}
\end{thm}

$\forall\hat{x}\in\Gamma_1$ and $n\geq N$. Define
\begin{align*}
    \mathcal{R}_{n}&=\{\mathcal{P}^{an(r+\chi)}_{anr}(\hat{y})\subset\mathcal{P}(\hat{x}):\mathcal{P}^{an(r+\chi)}_{anr}(\hat{y})\cap\Gamma_{1}\neq\emptyset\},\\
    \mathcal{F}^{s}_{n}&=\{\mathcal{P}^{0}_{anr}(\hat{y})\subset\mathcal{P}(\hat{x}):\mathcal{P}^{0}_{anr}(\hat{y})\cap\Gamma_{1}\neq\emptyset\},\\
    \mathcal{F}^{u}_{n}&=\{\mathcal{P}^{an(r+\chi)}_{0}(\hat{y})\subset\mathcal{P}(\hat{x}):\mathcal{P}^{an(r+\chi)}_{0}(\hat{y})\cap\Gamma_{1}\neq\emptyset\}.
\end{align*}

For each $A\subset\mathcal{P}(\hat{x})$, define
\begin{align*}
    N(n,A)&=\#\{R\in\mathcal{R}_{n}:R\cap A\neq\emptyset\},\\
    N^{s}(n,\hat{y},A)&=N(n,\overline{\zeta}^{s}(\hat{y})\cap\Gamma_{1}\cap A),\\
    N^{u}(n,\hat{y},A)&=N(n,\zeta^{u}(\hat{y})\cap\Gamma_{1}\cap A),\\
    \hat{N}^{s}(n,A)&=\#\{R\in\mathcal{F}^{s}_{n}:R\cap A\neq\emptyset\},\\
    \hat{N}^{u}(n,A)&=\#\{R\in\mathcal{F}^{u}_{n}:R\cap A\neq\emptyset\}.
\end{align*}
  Obviously, $\mathcal{R}_{n}\subset\mathcal{F}^{s}_{n}\cap\mathcal{F}^{u}_{n}$. If they are equal, we can get the local product structure, and the Theorem \ref{4.3} holds. However, for general situation, it does not always exist. Thus, we want to prove the result of a subexponential local product structure. 

Since $\mathcal{R}_{n}\subset\mathcal{F}^{s}_{n}\\mathcal{F}^{u}_{n}$, We can immediately get
\begin{lem}\label{4.4}
     For every $\hat{x}\in \Gamma_{1}$ and $n\geq n_{1}$, we have
     \begin{center}
         $N(n,\pi^{-1}B_{n}(x,e^{-nr})\cap\Gamma_{1})\leq \hat{N}^{s}(n,\pi^{-1}B_{n}(x,e^{-nr}))\hat{N}^{u}(n,\pi^{-1}B_{n}(x,e^{-nr}))$.
     \end{center}
\end{lem}

On the other hand, we can prove following two lemmas.
\begin{lem}\label{4.5}
    For every $\hat{x}\in \Gamma_{2}$ and $n\geq n_{2}$, we have
    \begin{center}
        $\hat{\mu}(\pi^{-1}B_{n}(x,e^{-nr}))\leq CN(n,\pi^{-1}B_{n}(x,e^{-nr})\cap\Gamma_{1})e^{-2anr(h-\epsilon)-an\chi(h-\epsilon)+n\epsilon}$.
    \end{center}
\end{lem}
\begin{proof}
    By Proposition \ref{4.2} and (\ref{19}), $\forall\hat{x}\in \Gamma_{2}$,
    \begin{align*}
    N(n,\pi^{-1}B_{n}(x,e^{-nr})\cap\Gamma_{1})&\geq \frac{\hat{\mu}(\pi^{-1}B_{n}(x,e^{-nr})\cap\mathcal{P}(\hat{x})\cap\Gamma_{1})}{max\{\hat{\mu}(R): R\in N(n,\pi^{-1}B_{n}(x,e^{-nr}))\}}\\
    &\geq C^{-1}\hat{\mu}(\pi^{-1}B_{n}(x,e^{-nr}))e^{2anr(h-\epsilon)+an\chi(h-\epsilon)-n\epsilon}.
    \end{align*}
    Thus,
    \begin{center}
        $\hat{\mu}(\pi^{-1}B_{n}(x,e^{-nr}))\leq CN(n,\pi^{-1}B_{n}(x,e^{-nr})\cap\Gamma_{1})e^{-2anr(h-\epsilon)-an\chi(h-\epsilon)+n\epsilon}$
    \end{center}
\end{proof}

\begin{lem}\label{4.6}
   For every $\hat{x}\in \Gamma_{1}$ and $n\geq n_{1}$, we have
     \begin{center}
         $N^{s}(n,\hat{x},\pi^{-1}B_{n}(x,e^{-nr}))\leq C \mu^{s}_{x}(B^{s}(x,4e^{-nr}))e^{anr(h+\epsilon)}$,
     \end{center} 
     \begin{center}
          $N^{u}(n,\hat{x},\pi^{-1}B_{n}(x,e^{-nr}))\leq C \hat{\mu}^{u}_{\hat{x}}(\tilde{B}_{n}^{u}(\hat{x},4e^{-nr}))e^{an(r+\chi)(h+\epsilon)}$.
     \end{center}
\end{lem}
\begin{proof}
    We only prove the first inequality, the proof of the second inequality is similar.
   For a given $R\in N^s(n,\hat{x},\pi^{-1}B_{n}(x,e^{-nr}))$. Then there exists a point $\hat{z}\in R$ satisfies
 $\hat{z}\in\tilde{\zeta^{s}}(\hat{x})$ and $z\in B_n(x,e^{-nr})$. By (\ref{41}) , the stable part of $R$ is contained in $\pi^{-1}B^s(x,e^{-nr})$. Hence , for any $w$ in the same stable part,
 \begin{center}
     $d(x,w)\leq d(x,z)+d(z,w)<2 e^{-nr}$.
 \end{center}
   Therefore the sttable parts of all atoms counted by $N^s$ are contained in $\pi^{-1}B^s(x,2e^{-nr})$.
   
   Combine with (\ref{21}), we have
   \begin{align*}
        N^{s}(n,\hat{x},\pi^{-1}B_{n}(x,e^{-nr}))&\leq \frac{\hat{\mu}^{s}_{x}(\pi^{-1}B^s(x,4e^{-nr}))}{min\{\hat{\mu}^{s}_{\hat{x}}(R):R\in N^{s}(n,\hat{x},\pi^{-1}B_{n}(x,e^{-nr}))\}}\\
        &\leq C\mu^{s}_{x}(B^{s}(x,4e^{-nr}))e^{anr(h+\epsilon)}
        \end{align*}
       
\end{proof}

By above three lemmas, to get Theorem \ref{4.3}, we just need to prove the relationship between  $\hat{N}^{s}(n,\pi^{-1}B_{n}(y,e^{-nr})\cap\Gamma_{1})$ and $N^{s}(n,\hat{y},\pi^{-1}B_{n}(y,e^{-nr})$, $\hat{N}^{u}(n,\pi^{-1}B_{n}(y,e^{-nr})\cap\Gamma_{1})$ and $N^{u}(n,\hat{y},\pi^{-1}B_{n}(y,e^{-nr})$ .

\begin{lem}\label{4.7}
    $\forall\hat{x}\in\Gamma_{1}$, $\hat{y}\in\mathcal{P}(\hat{x})$ and $n\geq n_{1}$,
    \begin{center}
        $\hat{N}^{s}(n,\pi^{-1}B_{n}(y,e^{-nr})\cap\Gamma_{1})\geq N^{s}(n,\hat{y},\pi^{-1}B_{n}(y,e^{-nr}))C^{-2}e^{-2anr\epsilon}$,
    \end{center}
    \begin{center}
         $\hat{N}^{u}(n,\pi^{-1}B_{n}(y,e^{-nr})\cap\Gamma_{1})\geq N^{u}(n,\hat{y},\pi^{-1}B_{n}(y,e^{-nr}))C^{-2}e^{-2an(r+\chi)\epsilon}$,
    \end{center}
\end{lem}
\begin{proof}
    According to the definition of $\hat{N}^{s}$, 
    \begin{equation}\label{23}
        \hat{N}^{s}(n,\pi^{-1}B_{n}(y,e^{-nr})\cap\Gamma_{1})\geq\hat{N}^{s}(n,\overline{\zeta}^{s}(\hat{y})\cap\pi^{-1}B_{n}(y,e^{-nr})\cap\Gamma_{1}).
    \end{equation}
    Given $R^{s}\in\hat{N}^{s}(n,\overline{\zeta}^{s}(\hat{y})\cap\pi^{-1}B_{n}(y,e^{-nr})\cap\Gamma_{1})$. For each $\hat{z}\in\bar{\zeta}^{s}(\hat{y})\cap\pi^{-1}B_{n}(y,e^{-nr})\cap\Gamma_{1}$ with $R^{s}=\mathcal{P}^{0}_{anr}(\hat{z})$, we have $R=\mathcal{P}^{an(r+\chi)}_{anr}(\hat{z})\in N^{s}(n,\hat{y},\pi^{-1}B_{n}(y,e^{-nr}))$. Write $T_{n}$ be the number of $R$ corresponding to given $R^{s}$,
    \begin{align*}
        T_{n}&\leq \frac{\hat{\mu}^{s}_{\hat{y}}(R^{s})}{min\{\hat{\mu}^{s}_{\hat{y}}(R):R\in R^{s},R\in N^{s}(n,\hat{y},\pi^{-1}B_{n}(y,e^{-nr}))\}}\\
        &=\frac{\hat{\mu}_{\hat{y}}^{s}(\mathcal{P}^{0}_{anr}(\hat{z}))}{min\{\hat{\mu}^{s}_{\hat{y}}(\mathcal{P}_{anr}^{an(r+\chi)}(\hat{w})):\hat{w}\in R^{s}\cap\Gamma_{1}\cap\overline{\zeta}^{s}(\hat{y})\cap\pi^{-1}B_{n}(y,e^{-nr})\}}\\
        &\leq\frac{Ce^{-anr(h-\epsilon)}}{C^{-1}e^{-anr(h+\epsilon)}}\\
        &=C^{2}e^{2anr\epsilon}.
    \end{align*}
Therefore, 
\begin{center}
    $\hat{N}^{s}(n,\overline{\zeta}^{s}(\hat{y})\cap\pi^{-1}B_{n}(y,e^{-nr})\cap\Gamma_{1})\geq C^{-2}N^{s}(n,\hat{y},\pi^{-1}B_{n}(y,e^{-nr}))e^{-2anr\epsilon}$.
\end{center}
Together with (\ref{23}), we obtain the first inequality of this lemma. The second can be similarly obtained.
\end{proof}

\begin{lem}\label{4.8}
    For every $\hat{x}\in \Gamma_{1}$ and $n\geq n_{1}$, we have
    \begin{center}
        $\hat{N}^{s}(n,\mathcal{P}(\hat{x}))\leq Ce^{anr(h+\epsilon)}$,
        \begin{center}
            $\hat{N}^{u}(n,\mathcal{P}(\hat{x}))\leq Ce^{an(r+\chi)(h+\epsilon)}$.
        \end{center}
    \end{center}
\end{lem}
\begin{proof}
    By the definition of $\mathcal{P}$, we can see that $\mathcal{P}(\hat{x})=\bigcup\limits_{\hat{z}\in\mathcal{P}(\hat{x})}\mathcal{P}_{0}^{an(r+\chi)}(\hat{z})$. Therefore,
    \begin{align*}
         \hat{\mu}(\mathcal{P}(\hat{x}))&=\sum\limits_{R\in\hat{N}^{u}(n,\mathcal{P}(\hat{x}))}\hat{\mu}(R)\\
         &\ge\hat{N}^{u}(n,\mathcal{P}(\hat{x}))\times\min\{\hat{\mu}(R):R\in\hat{N}^{u}(n,\mathcal{P}(\hat{x}))\}\\
        &\geq C^{-1}\hat{N}^{u}(n,\mathcal{P}(\hat{x}))e^{-an(r+\chi)(h+\epsilon)}.
    \end{align*}
The first inequality holds because different $R\in\hat{N}^{u}(n,\mathcal{P}(\hat{x}))$ are mutually disjoint. The second inequality holds because of (\ref{48}). Combining with $\hat{\mu}(\mathcal{P}(\hat{x}))\leq1$, we has proved the second inequality of this lemma, the second is similarly  obtained.

\end{proof}

\begin{lem}\label{4.10}
    For each $\hat{x}\in\Gamma_{2}$, then for $\hat{\mu}$-a.e. $\hat{y}\in\mathcal{P}(\hat{x})$,
    \begin{center}
$\displaystyle\limsup_{n\rightarrow\infty}\frac{\hat{N}^{s}(n,\pi^{-1}B_{n}(y,e^{-nr})\cap\Gamma_{1})}{N^{s}(n,\hat{y},\pi^{-1}B_{n}(y,e^{-nr}))}e^{-5anr\epsilon-3an\chi\epsilon}<1$.
    \end{center}
    \begin{center}
        $\displaystyle\limsup_{n\rightarrow\infty}\frac{\hat{N}^{u}(n,\pi^{-1}B_{n}(y,e^{-nr})\cap\Gamma_{1})}{N^{u}(n,\hat{y},\pi^{-1}B_{n}(y,e^{-nr}))}e^{-5anr\epsilon-3an\chi\epsilon}<1$.
    \end{center}
\end{lem}

\begin{proof}
    The proof of the first inequality is similar to \cite{shu2010dimension} Lemma 3.11. Thus, we only prove the second inequality.
    
    Define
    \begin{center}
        $H=\{\hat{y}\in\Gamma_{2}:\displaystyle\limsup_{n\rightarrow\infty}\frac{\hat{N}^{u}(n,\pi^{-1}B_{n}(y,e^{-nr})\cap\Gamma_{1})}{N^{u}(n,\hat{y},\pi^{-1}B_{n}(y,e^{-nr}))}e^{-5anr\epsilon-3an\chi\epsilon}\geq1\}$.
    \end{center}
 Next, we prove $\hat{\mu}(H)=0$. By contradiction, we assume $\hat{\mu}(H)>0$.
By Proposition \ref{4.2} and (\ref{20}), (\ref{30}),  for every $\hat{y}\in\Gamma_{2}$ and $n\geq n_{2}$,
\begin{equation}
    \begin{aligned}
        N^{u}(n,\hat{y},\pi^{-1}B_{n}(y,e^{-nr}))&\geq\frac{\hat{\mu}^{u}_{\hat{y}}(\pi^{-1}B_{n}(y,e^{-nr})\cap\mathcal{P}(\hat{y})\cap\Gamma_{1})}{\max\{\hat{\mu}^{u}_{\hat{y}}(R):R\in N^{u}(n,\hat{y},\pi^{-1}B_{n}(y,e^{-nr}))\}}\\
        &\geq C^{-1}\hat{\mu}^{u}_{\hat{y}}(\tilde{B}^{u}_{n}(\hat{y},e^{-nr}))e^{an(r+\chi)(h-\epsilon)-n\epsilon}\\
        &\geq C^{-2}e^{an(r+\chi)(h-\epsilon)-n(h+r\delta^{u}+\epsilon)-n\epsilon}.
    \end{aligned}
\end{equation}

For any $\hat{y}\in H$, there exist a sequence $\{m_{j}\}^{\infty}_{j=1}=\{m_{j}(\hat{y})\}^{\infty}_{j=1}$ such that 
\begin{equation}\label{39}
    \hat{N}^{u}(m_j,\pi^{-1}B_{m_j}(y,e^{-m_jr})\cap\Gamma_{1})\geq\frac{1}{2}N^{u}(m_j,\hat{y},\pi^{-1}B_{m_j}(y,e^{-m_jr}))e^{5am_jr\epsilon+3am_j\chi\epsilon}.
\end{equation}
Put $H^{\prime}\subset H$ satisfies that for each $\hat{y}\in H$, 
\begin{center}
    $\lim\limits_{n\rightarrow\infty}-\frac{1}{n}\log\hat{\mu}_{\hat{y}}^{u}(\tilde{B}^{u}_{n}(\hat{y},e^{-nr}))=h+r\delta^{u}$.
\end{center}
We can see that $\hat{\mu}(H^{\prime})=\hat{\mu}(H)>0$. Then we can find $\hat{y}\in H$ such that
\begin{center}
    $\hat{\mu}^{u}_{\hat{y}}(H)=\hat{\mu}^{u}_{\hat{y}}(H^{\prime})=\hat{\mu}^{u}_{\hat{y}}(H^{\prime}\cap\zeta^{u}(\hat{y}))>0$,
\end{center}
\begin{center}
    $h^{r}_{\hat{\mu}^{u}_{\hat{y}}}(\hat{f},\hat{x})=h+r\delta^{u}$, $\forall\hat{x}\in H^{\prime}\cap\zeta^{u}(\hat{y})$.
\end{center}
In the following proof process, we need to use the definition and related properties of $r$-neutralized Bowen topological entropy, we will introduce the specific content in detail in Appendix \ref{appendixB}. By Theorem \ref{B.3}, we have
\begin{equation}\label{37}
    h^{B}_{r}(f,\pi(H^{\prime}\cap\zeta^{u}(\hat{y})))\geq h+r\delta^{u}.
\end{equation}
Consider the countable collection of balls
\begin{center}
    $\mathcal{B}=\{B_{m_{j}(\hat{z})}(z,4e^{-m_{j}(\hat{z})r}):z\in \pi(H^{\prime}\cap\zeta^{u}(\hat{y}))\}_{j=1}^{\infty}$.
\end{center}
By Proposition \ref{cover lem}, for each $L>0$, there exist $\{z_{i}\in \pi(H^{\prime}\cap\zeta^{u}(\hat{y}))\}_{i=1}^{\infty}$ and $\{t_{i}\}$ with $t_{i}\in\{m_{j}(z)\}_{j=1}^{\infty}$, $t_{i}>L$, such that there exist a subcover $\mathcal{C}\subset\mathcal{B}$ of $\pi(H^{\prime}\cap\zeta^{u}(\hat{y}))$, denote by
\begin{center}
    $\{B_{t_{i}}(z_{i},4e^{-t_{i}r})\}_{i=1}^{\infty}$,
\end{center}
and every $\pi^{-1}B_{t_{i}}(z_{i},4e^{-t_{i}r})\cap\Gamma_{1}$ appears in the sum $\sum\limits_{i;t_{i}=q}\hat{N}^{u}(q,\pi^{-1}B_{t_{i}}(z_{i},4e^{-t_{i}r})\cap\Gamma_1)$ at most $e^{ 3qd\delta}$ times since $\pi$ is bijection on unstable direction. Thus
\begin{equation}\label{38}
    \sum\limits_{i;t_{i}=q}\hat{N}^{u}(q,\pi^{-1}B_{t_{i}}(z_{i},4e^{-t_{i}r})\cap\Gamma_1)\leq e^{ 3qd\delta}\hat{N}^{u}(q,\mathcal{P}(\hat{y}))
\end{equation}
Together with (\ref{39})-(\ref{38}) and Lemma \ref{4.8}, we have
\begin{align*}
    M_{L,r}^{h+r\delta^{u}-\epsilon}(f,\pi(H^{\prime}\cap\zeta^{u}(\hat{y})))&\leq\sum\limits_{i=1}^{\infty}e^{-t_{i}(h+r\delta^{u}-\epsilon)}\\
    &\leq\sum_{i=1}^{\infty}2C^{2}\cdot\hat{N}^{u}(t_{i},\pi^{-1}B_{t_{i}}(z_{i},e^{-t_{i}r})\cap\Gamma_{1})e^{3t_{i}\epsilon-5at_{i}r\epsilon-3at_{i}\chi\epsilon-at_{i}(r+\chi)(h-\epsilon)}\\
&\leq2C^{2}\sum_{q=1}^{\infty}e^{3q\epsilon-5aqr\epsilon-3aq\chi\epsilon-aq(r+\chi)(h-\epsilon)}\sum_{i;t_{i}=q}\hat{N}^{u}(t_{i},\pi^{-1}B_{t_{i}}(z_{i},e^{-t_{i}r})\cap\Gamma_{1})\\
&\leq2C^{2}\sum\limits_{q=1}^{\infty}e^{3q\epsilon-5aqr\epsilon-3aq\chi\epsilon-aq(r+\chi)(h-\epsilon)}\cdot e^{3qd\delta}\hat{N}^{u}(q,\mathcal{P}(\hat{y}))\\
&\leq2C^{3}\sum\limits_{q=1}^{\infty}e^{3q\epsilon-3aqr\epsilon-aq\chi\epsilon+3qd\delta}\\
&<+\infty.
\end{align*}
The final inequality holds since we can choose $\delta<\frac{(3ar+a\chi-3)\epsilon}{3d}$.
Choose $L$ and $t_{i}$ large enough , then
\begin{center}
    $h^{B}_{r}(f,\pi(H^{\prime}\cap\zeta^{u}(\hat{y})))\leq h+r\delta^{u}-\epsilon<h+r\delta^{u}$,
\end{center}
 which contradicts (\ref{37}). Hence, we have $\hat{\mu}(H)=0$, which proving the second inequality. 
\end{proof}

According to Lemma \ref{4.10}, for each $\epsilon>0$, there exist $\Gamma_{\epsilon}\subset\Gamma_{2}$ with $\hat{\mu}(\Gamma_{\epsilon})>1-30\epsilon$ and $n_{\epsilon}\geq1$ such that $\forall \hat{x}\in\Gamma_{\epsilon}$, $\forall n\geq n_{\epsilon}$, we have
\begin{equation}\label{24}
    \hat{N}^{s}(n,\pi^{-1}B_{n}(x,e^{-nr})\cap\Gamma_{1})\leq N^{s}(n,\hat{x},\pi^{-1}B_{n}(x,e^{-nr}))e^{5anr\epsilon+3an\chi\epsilon},
\end{equation}
\begin{equation}\label{25}
     \hat{N}^{u}(n,\pi^{-1}B_{n}(x,e^{-nr})\cap\Gamma_{1})\leq N^{u}(n,\hat{x},\pi^{-1}B_{n}(x,e^{-nr}))e^{5anr\epsilon+3an\chi\epsilon}
\end{equation}

    \begin{proof}[Proof of Theorem 4.5]
 For each $R\in N(n,\pi^{-1}B_{n}(x,2e^{-nr})\cap\Gamma_{1})$, we have $R\subset\pi^{-1}B_{n}(x,3e^{-nr})$. Hence,
 \begin{equation}\label{32}
   \begin{aligned}
         \hat{\mu}(\pi^{-1}B_{n}(x,3e^{-nr})\cap\mathcal{P}(\hat{x}))&\geq N(n,\pi^{-1}B_{n}(x,2e^{-nr})\cap\Gamma_{1})\min\{\hat{\mu}(R)\}\\
     &\geq C^{-1}N(n,\pi^{-1}B_{n}(x,2e^{-nr})\cap\Gamma_{1})e^{-(2anr+an\chi)(h+\epsilon)}.
     \end{aligned}  
 \end{equation}
     The minimum in the first inequality is taken over all $R\in N(n,\pi^{-1}B_{n}(x,2e^{-nr})\cap\Gamma_{1}$.

     Next, we estimate $N(n,\pi^{-1}B_{n}(x,2e^{-nr})\cap\Gamma_{1})$. On the one hand, 
     \begin{equation}
          \begin{aligned}
            &N(n,\pi^{-1}B_{n}(x,2e^{-nr})\cap\Gamma_{1})\geq\sum\limits_{\hat{z}}N^{u}(n,\hat{z},\mathcal{P}^{0}_{anr}(\hat{z})\cap\pi^{-1}B_{n}(z,e^{-nr}))\\
           &\geq\hat{N}^{s}(n,\pi^{-1}B_{n}(x,e^{-nr})\cap\Gamma_{2})\times \inf\limits_{\hat{z}}\{N^{u}(n,\hat{z},\mathcal{P}^{0}_{anr}(\hat{z})\cap\pi^{-1}B_{n}(z,e^{-nr}))\}.
      \end{aligned}
     \end{equation}
 where $\hat{z}\in\pi^{-1}B_{n}(x,e^{-nr})\cap\Gamma_{2}$   .
         
By (\ref{27}), for any $\hat{z}\in\Gamma_{1}$, we have
\begin{center}
    $\zeta^{u}(\hat{z})\cap\mathcal{P}^{0}_{anr}(\hat{z})\cap\tilde{B}^{u}_{n}(\hat{z},e^{-nr})\subset \zeta^{u}(\hat{z})\cap\mathcal{P}^{0}_{anr}(\hat{z})\cap\pi^{-1}B_{n}(z,e^{-nr})$,
\end{center}
therefore by  (\ref{21}), (\ref{30}) and (\ref{22}),
\begin{equation}
    \begin{aligned}
     N^{u}(n,\hat{z},\pi^{-1}B_{n}(x,e^{-nr})\cap\mathcal{P}^{0}_{anr}(\hat{z}))&\geq\frac{\hat{\mu}_{\hat{z}}^{u}(\pi^{-1}B_{n}(x,e^{-nr})\cap\mathcal{P}^{0}_{anr}(\hat{z})\cap\Gamma_{1})} {\max\{\hat{\mu}_{\hat{z}}^{u}(R)\}}\\
    &\geq C^{-1}e^{an(r+\chi)(h-\epsilon)}e^{-n(r\delta^{u}+h+\epsilon)}\\
    &\geq C^{-2}\hat{\mu}^{u}_{\hat{x}}(\tilde{B}_{n}^{u}(\hat{x},e^{-nr}))e^{an(r+\chi)(h-2\epsilon)}.
\end{aligned}
\end{equation}
The maximum in the first inequality is taken over all $R\in N^{u}(n,\hat{z},\pi^{-1}B_{n}(x,e^{-nr})\cap\mathcal{P}^{0}_{anr}(\hat{z}))$. The last inequality holds due to $a(r+\chi)\geq 2$.

According to Lemma \ref{4.7} , we apply the same proof method to $\hat{N}^{s}(n,\pi^{-1}B_{n}(x,e^{-nr})\cap\Gamma_{2})$, thus we have
\begin{equation}\label{31}
\hat{N}^{s}(n,\pi^{-1}B_{n}(x,e^{-nr})\cap\Gamma_{2})\geq C^{-2}N^{s}(n,\hat{x},\pi^{-1}B_{n}(x,e^{-nr}))e^{-2anr\epsilon}.
\end{equation}
 Since
  \begin{equation}\label{33}
   \begin{aligned}
       N^{s}(n,\hat{x},\pi^{-1}B_{n}(x,e^{-nr}))&\geq\frac{\hat{\mu}^{s}_{\hat{x}}(\pi^{-1}B^s(x,c_se^{-nr})\cap\mathcal{P}(\hat{x})\cap\Gamma_{2})}{\max\{\hat{\mu}_{\hat{x}}^{s}(R)\}}\\
      &\geq \frac{1}{2C^2}\hat{\mu}^{s}_{\hat{x}}(\pi^{-1}B^s(x,c_se^{-nr})e^{anr(h-\epsilon)}.
  \end{aligned}   
  \end{equation}
where the maximum in the first inequality is taken over all $R\in N^{s}(n,\hat{x},\pi^{-1}B_{n}(x,e^{-nr}))$, and the last inequality holds if we select $\hat{x}$ such that (\ref{35}) holds for $\Gamma_2$.
According to (\ref{29}), there exists $\bar{C}\ge1$ such that
\begin{equation}\label{42}
    \bar{C}^{-1}e^{-nr(d^{s}+\epsilon)}\leq\mu_x^s(B^s(x,c_se^{-nr}))\leq  \bar{C}e^{-nr(d^{s}-\epsilon)}.
\end{equation}
Thus, 
\begin{equation}\label{45}
    \mu^s_x(B^s(x,c_se^{-nr}))\geq \frac{1}{C\bar{C}}\mu^s_x(B^s(x,e^{-nr}))e^{-2nr\epsilon}.
\end{equation}
By (\ref{32})-(\ref{45}), for each $\hat{x}\in\Gamma_{2}$, $n\geq \max\{n_{1},n_{2}\}$, we have 
\begin{center}
    $\mu^{s}_{x}(B^{s}(x,e^{-nr}))\hat{\mu}^{u}_{\hat{x}}(\tilde{B}^{u}_{n}(\hat{x},e^{-nr}))\leq2C^{8}\bar{C}\mu(B_{n}(x,4e^{-nr}))e^{7anr\epsilon+3an\chi\epsilon+2nr\epsilon}$.
\end{center}
    
    Now we prove another inequality. By Lemma \ref{4.4}-\ref{4.6} and (\ref{24}), (\ref{25}), for any $\hat{x}\in\Gamma_{\epsilon}$, $n\geq \max{n_{1},n_{2},n_{\epsilon}}$, we have
    \begin{equation}
        \mu(B_{n}(x,e^{-nr}))\leq C^{3}\mu^{s}_{x}(B^{s}(x,4e^{-nr}))\hat{\mu}^{u}_{\hat{x}}(\tilde{B}^{u}_{n}(\hat{x},4e^{-nr}))e^{14anr\epsilon+8an\chi\epsilon+n\epsilon}.
    \end{equation}

        Take $C^{\prime}=2C^{8}\bar{C}$, $N=\max\{n_{1},n_{2},n_{\epsilon}\}$, $\overline{\Gamma}=\Gamma_{\epsilon}$, $b=30$ and $t=14ar+8a\chi+1$, we have finished the proof of the Theorem \ref{4.3}.

\end{proof}

 \begin{proof}[Proof of Theorem 1.2] According to Theorem \ref{4.3}, and (\ref{29}), (\ref{30}), let $n\rightarrow\infty$ and $\epsilon\rightarrow0$, we have for $\mu$-a.e.$x\in M$, 
 \begin{equation}
     h^{r}_{\mu}(f)\leq h_{\mu}(f)+r(\delta^{u}+d^{s})
 \end{equation}
\begin{equation}
    \underline{h}_{\mu}^{r}(f)\geq h_{\mu}(f)+r(\delta^{u}+d^{s})
\end{equation}
By \cite{shu2010dimension} Theorem 2.1, we see that for $\mu$-a.e.$x\in M$,
\begin{equation}
    d_{\mu}=\delta^{u}+d^{s}.
\end{equation}
Together with above three formulas, we have finished the proof of the Theorem  \ref{1.2}.
\end{proof}

\subsection{The case of nonergodic measure}
The proof is similar to section \ref{section3.2} by using Proposition \ref{density lem}.

\appendix
\section{the construction of the partition }\label{appendixA}
In this Appendix, we introduce the construction of the special partition $\mathcal{P}$ on section \ref{section4}. Firstly, refer to \cite{barreira2007nonuniform} \cite{ledrappier1985metric2}\cite{shu2010dimension} , we introduce the notation of Lyapunov chart for endomorphisms.

Write $\mathbb{R}^{dim M}=\mathbb{R}^{u}\times\mathbb{R}^{s}$,  $(u=dimE^{u}(\hat{x}), s=dimE^{s}(\hat{x}))$. For each $v\in \mathbb{R}^{dim M}$, we write $(v^{s},v^{u})$ as its coordinate with this splitting. Let $|v|=max\{|v^{s}|, |v^{u}|\}$, which $|v^{i}|$ be the  Euclidean norm defined on $\mathbb{R}^{i}$, $i=s,u$. Define $D^{u}(r)$ be the closed disk in $\mathbb{R}^{u}$ of radius $r$ centered at 0. Similarly, we define $D^{s}(r)$. Let $D(r)=D^{s}(r)\times D^{u}(r)$. 

$\lambda_{s}$ and $\lambda_{u}$ are defined as Section \ref{section4}. Now we give the definition of Lyapunov charts.
\begin{defin}\label{A.1}
For a given $\epsilon\in (0,min\{-\lambda_{s}, \lambda_{u}\}/200)$, there exist a Borel $\hat{f}$- invariant set $\hat{\Lambda}^{\prime}\subset \hat{\Lambda}$ with $\hat{\mu}(\hat{\Lambda}^{\prime})>1-2\epsilon$ and a measure function $g:\hat{\Lambda}^{\prime}\rightarrow [1,+\infty)$ with $g(\hat{f}^{\pm1}\hat{x})\leq e^{\epsilon}g(\hat{x})$ such that for each $\hat{x}\in \hat{\Lambda}^{\prime}$, one can define an embedding $\Phi_{\hat{x}}:D(g^{-1}(\hat{x}))\rightarrow M$ with 
\begin{description}
    \item[(1)]$\Phi_{\hat{x}}(0)=x$, and $T_{0}\Phi_{\hat{x}}$ takes $\mathbb{R}^{i}$ to $E^{i}(\hat{x})$, $i=u,s$; 
    \item[(2)]Let $f_{\hat{x}}=\Phi^{-1}_{\hat{f}\hat{x}}\circ f\circ \Phi_{\hat{X}}$,  $f^{-1}_{\hat{x}}=\Phi^{-1}_{\hat{f}^{-1}\hat{x}}\circ f^{-1}_{x_{-1}}\circ \Phi_{\hat{X}}$, then
    \begin{center}
        $|T_{0}f_{\hat{x}}v|\geq e^{\lambda_{u}-\epsilon}|v|$, $\forall v\in\mathbb{R}^{u}$,
    \end{center}
    \begin{center}
        $|T_{0}f_{\hat{x}}v|\leq e^{\lambda_{s}+\epsilon}|v|$, $\forall v\in\mathbb{R}^{s}$;
    \end{center}
    \item[(3)]Let $L_{g}$ be the Lipschitz constant of $g$, then
    \begin{center}
        $L(f_{\hat{x}}-T_{0}f_{\hat{x}})\leq\epsilon$, $L(f^{-1}_{\hat{x}}-T_{0}f^{-1}_{\hat{x}})\leq\epsilon$ 
    \end{center}
    and
    \begin{center}
        $L(Tf_{\hat{x}})$, $L(T_{\hat{x}})\leq g(\hat{x})$.
    \end{center}
    \item[(4)]$\forall v_{1}$, $v_{2}\in D(g(\hat{x})^{-1})$, $\exists \rho>0$ such that
    \begin{center}
    $\rho^{-1}d(\Phi_{\hat{x}}v_{1}, \Phi_{\hat{x}}v_{2})\leq |v_{1}-v_{2}|\leq g(\hat{x})d(\Phi_{\hat{x}}v_{1}, \Phi_{\hat{x}}v_{2})$;    
    \end{center}
    \item[(5)]Put $\lambda=\lambda(\epsilon)>0$ be a number that depending on Lyapunov exponents, such that for each $v\in D(e^{-\lambda-\epsilon}g(\hat{x})^{-1})$, we have $|f^{\pm1}_{\hat{x}}v|\leq e^{\lambda}|v|$.  In particular, 
    \begin{center}
        $f^{\pm1}_{\hat{x}}D(e^{-\lambda-\epsilon}g(\hat{x})^{-1})\subset D(g(\hat{f}^{\pm1}\hat{x})^{-1})$.
    \end{center}
\end{description}
We call the system of local cahrts $\{\Phi_{\hat{x}}:\hat{x}\in\hat{\Lambda}^{\prime}\}$, which satisfying above (1)-(5), $(\epsilon, g)$-charts. 
\end{defin}

Next, we construct a special partition. Given two measurable partitions $\zeta_{1}$ and $\zeta_{2}$ of measurable space $(X,m)$ with $\zeta_{1}>\zeta_{2}$.

Let$\{\Phi_{\hat{x}}:\hat{x}\in\hat{\Lambda}^{\prime}\}$ be a $(\epsilon,g)$- charts and $\delta$ be a reduction factor. For any $\hat{x}\in\hat{\Lambda}^{\prime}$, define $f_{\hat{x}}^{0}=I$, $f^{n}_{\hat{x}}=f_{\hat{f}^{n-1}\hat{x}}\circ\cdots\circ f_{\hat{x}}$, $f^{-n}_{\hat{x}}=f^{-1}_{\hat{f}^{-n+1}\hat{x}}\circ\cdots\circ f^{-1}_{\hat{x}}$ for each $n\geq1$. Then we define
\begin{center}
    $S_{\delta}^{cs}(\hat{x})=\{z\in D(g(\hat{x})^{-1}):|f^{n}_{\hat{x}}(z)|\leq\delta g(\hat{f}^{n}\hat{x})^{-1}, n\geq0\}$,
\end{center}
\begin{center}
    $S_{\delta}^{cu}(\hat{x})=\{z\in D(g(\hat{x})^{-1}):|f^{-n}_{\hat{x}}(z)|\leq\delta g(\hat{f}^{-n}\hat{x})^{-1}, n\geq0\}$.
\end{center}

We call a partition $\mathcal{P}$ is adapted to $(\{\Phi_{\hat{x}}\},\delta)$ if for $\mu-$a.e. $\hat{x}\in\hat{\Lambda}^{\prime}$,
\begin{center}
    $\pi(\mathcal{P}^{-}(\hat{x}))\subset\Phi_{\hat{x}}S_{\delta}^{cs}(\hat{x})$,
\end{center}
\begin{center}
    $\pi(\mathcal{P}^{+}(\hat{x}))\subset\Phi_{\hat{x}}S_{\delta}^{cu}(\hat{x})$.
\end{center}
where $\mathcal{P}^{-}=\bigvee\limits_{n=0}^{\infty}\hat{f}^{-n}\mathcal{P}$, $\mathcal{P}^{+}=\bigvee\limits_{n=0}^{\infty}\hat{f}^{n}\mathcal{P}$.

In Lemma 3.1 of \cite{shu2010dimension}, L. Shu 
  obtained the following lemma by modifying the definition of $\Phi$ in Lemma 4.2.1 of \cite{liu2008invariant}. This lemma illustrates the existence of this special partition.

\begin{lem}\label{A.2}
    For all $\delta\in(0,e^{-\lambda-\epsilon})$, there exist a measurable partition $\mathcal{P}$ of $(\hat{M},\hat{\mu})$ which is adapted to $(\{\Phi_{\hat{x}}\},\delta)$, and satisfies $H_{\hat{\mu}}(\mathcal{P})<\infty$.  
\end{lem}
\begin{proof}
    Take $l>0$ such that $\tilde{\Lambda}=\{\hat{x}\in\hat{\Lambda}^{\prime}:g(\hat{x})\leq l\}$ has a $\hat{\mu}$ positive measure. For each $\hat{x}\in\tilde{\Lambda}$, we write
    \begin{center}
        $r^{+}(\hat{x})=\min\{k>0,\hat{f}^{k}\hat{x}\in\tilde{\Lambda}\}$,
    \end{center}
\begin{center}
    $r^{-}(\hat{x})=\min\{k>0,\hat{f}^{-k}\hat{x}\in\tilde{\Lambda}\}$.
\end{center}
Next, we define $\phi:\hat{M}\rightarrow (0,+\infty)$ by
\begin{equation}
   \phi(\hat{x})=\left\{
\begin{aligned}
&\min\{\delta,\rho_{0}\},  &\hat{x}\notin\tilde{\Lambda}\\
&\min\{\delta l^{-2}\exp\{-(\lambda+3\epsilon)\max\{r^{+}(\hat{x}),r^{-}(\hat{x})\},\rho_{0}\}\},  &\hat{x}\in \tilde{\Lambda}
\end{aligned}
\right.
\end{equation}
Obviously, $\log\phi$ is integrable.

According to Lemma 4.2.1 of \cite{liu2006dimension}, we construct a partition $\mathcal{P}$ with $H_{\hat{\mu}}(\mathcal{P})<\infty$ such that diam $\pi(\mathcal{P}(\hat{x}))\leq\phi(\hat{x})$ for all $\hat{x}\in\hat{M}$. By the recurrence function $r^{+}$, $r^{-1}$ and (5) of Definition \ref{A.1}, we have
\begin{center}
     $\pi(\mathcal{P}^{-}(\hat{x}))\subset\Phi_{\hat{x}}S_{\delta}^{cs}(\hat{x})$, $\pi(\mathcal{P}^{+}(\hat{x}))\subset\Phi_{\hat{x}}S_{\delta}^{cu}(\hat{x})$.
\end{center}

\end{proof}

Let $\zeta^{s}$ be a partition of $M$ which subordinate to $W^{s}$-manifolds with $\zeta^{s}>f^{-1}\zeta^{s}$. Denote by $\overline{\zeta}^{s}$ the lift of $\zeta^{s}$ to $(\hat{M},\hat{f})$. Let $\zeta^{u}$ be a partition of $M$ which subordinate to $W^{u}$-manifolds with $\zeta^{u}>\hat{f}\zeta^{u}$. Then we have

\begin{lem}\cite{liu2006dimension}
    Let $\lambda_{0}\leq\min\{|\lambda_{i}|,1\leq i\leq r\}$ and fix $\delta\in(0,e^{-\lambda-\epsilon})$. Let $\mathcal{P}$ be as constructed in Lemma \ref{A.2}. Then there exist some constant $\theta\geq1$ and a measurable function $n_{0}:\hat{M}\rightarrow\mathbb{Z}^{+}$ such that for $\hat{x}\in\hat{M}$ and $\forall n\geq n_{0}(\hat{x})$, 
    \begin{description}
        \item[(1)] $\pi(\mathcal{P}_{n}^{n}(\hat{x}))\subset B(x,\theta\delta e^{-n\lambda_{0}/2})$;
        \item[(2)]$\pi([\overline{\zeta}^{s}\vee\mathcal{P}^{0}_{n}](\hat{x}))\subset B^{s}(x,\theta\delta e^{-n\lambda_{0}/2})$, $[\zeta^{u}\vee\mathcal{P}^{n}_{0}](\hat{x})\subset \tilde{B}^{u}(\hat{x},\theta\delta e^{-n\lambda_{0}/2})$;
        \item[(3)]$\pi(\mathcal{P}^{-}(\hat{x}))\subset B^{s}(x,\theta\delta)$, $\pi(\mathcal{P}^{+}(\hat{x}))\subset \tilde{B}^{u}(\hat{x},\theta\delta)$. 
    \end{description}
\end{lem}

This lemma characterizes the geometric properties of $\mathcal{P}$ in $(\hat{M},\hat{f},\hat{\mu})$.

\section{r-neutralized Bowen topological entropy}\label{appendixB}
    In this section, we will introduce $r$-neutralized Bowen topological entropy. It plays a crucial role in the proof of the section 4. Now, refer to \cite{yang2024variational} and \cite{dong}, we first give the definition of the $r$-neutralized Bowen topological entropy in phase space. Its definition is similar to the Bowen topological entropy \cite{bowen1973topological}.

    Let $(X,d)$ be a compact metric space and $f:X\rightarrow X$ a continuous map. Fix $r>0$, $N\in \mathbb{N}$, for any $s>0$ and a nonempty set $Z\subset X$, for every $\{B_{n_{i}}(x_{i},e^{-n_{i}r})\}_{i\in I}$ which is a finite or countable cover of $Z$ with 
$n_{i}\geq N$ and $x_{i}\in X$ for each $i\in I$, we define
    \begin{center}
        $M^{s}_{N,r}(f,Z)=\inf\sum\limits_{i\in I}e^{-n_{i}s}$.
    \end{center}
where infimum is taken over all the covers $\{B_{n_{i}}(x_{i},e^{-n_{i}r})\}_{i\in I}$.
Since $M^{s}_{N,r}(f,Z)$ is increasing with respect to $N$, we put
\begin{center}
    $M^{s}_{r}(f,Z)=\lim\limits_{N\rightarrow\infty}M^{s}_{N,r}(f,Z)$.
\end{center}
As the definition process of the Bowen topological entropy, its value is decreasing with respect to $s$, and changes from $\infty$ to $0$. Hence we define the $r$-neutralized Bowen topological entropy as 
\begin{center}
    $h_{r}^{B}(f,Z)=\inf\{s:M^{s}_{r}(f,Z)=0\}=\sup\{s:M^{s}_{r}(f,Z)=\infty\}$.
\end{center}

From the above definition, we can see that the essential difference between Bowen topological entropy and $r$-neutralized Bowen topological entropy is that the latter replaces the Bowen ball with a $r$-neutralized Bowen ball.

With the definition of $r$-neutralized Bowen topological entropy, we have following theorem that can be used to prove Lemma \ref{4.10}.  
    \begin{thm}\renewcommand{\thethm}{B.1}\label{B.3}
        Let $f:M\rightarrow M$ be a $C^2$ non-degenerate endomorphism, and $\mu$ be a $f-$ invariant  measure on $M$. Put $\hat{\mu}\circ\pi^{-1}=\mu$. Let $\zeta^u$ be a measurable partition subordinate to unstable manifolds. Fix $\hat{y}\in\hat{M}$ for which the conditional measure $\hat{\mu}_{\hat{y}}^{u}$ of $\hat{\mu}$ with respect to $\zeta^{u}$ is well-defined. For each $\hat{E}\subset\hat{M}$ with $\hat{\mu}^{u}_{\hat{y}}(\hat{E})>0$, given $r>0$ and $0<s<\infty$. If $\underline{h}_{\hat{\mu}^u_{\hat{y}}}^{r}(\hat{f},\hat{x})\geq s$, for all $\hat{x}\in E$, then $h^{B}_{r}(f,\pi E)\geq s$.    
    \end{thm}

    \begin{proof}
        For a given $\epsilon>0$ and each $N>1$, we define
        \begin{center}
            $E_{N}=\{\hat{x}\in E:-\frac{1}{n}\log\hat{\mu}^{u}_{\hat{y}}(\pi^{-1}B_{n}(x,e^{-nr}))>s-\epsilon, \forall n\geq N\}$.
        \end{center}
We see that $\{E_{N}\}_{N\geq1}$ is an increasing sequence. Obviously, there exist $N_{0}>0$ such that $\hat{\mu}^{u}_{\hat{y}}(E_{N_{0}})>0$. Then, $\forall \hat{x}\in E_{N}$, $\forall n\geq N_{0}$,
\begin{equation}\label{40}
    \hat{\mu}^{u}_{\hat{y}}(\pi^{-1}B_{n}(x,e^{-nr}))\leq e^{-n(s-\epsilon)}.
\end{equation}
Put $k=\lfloor\frac{\log2}{r}\rfloor+1$ and $\forall N\geq N_0+k$, let $\mathcal{F}=\{B_{n_{i}}(z_{i},e^{-n_{i}r})\}$ be a cover of $\pi E_{N_{0}}$ such that 
\begin{center}
    $\pi E_{N}\cap B_{n_{i}}(z_{i},e^{-n_{i}r})\neq\emptyset$, $\forall n_{i}\geq N$.
\end{center}
It implies that each ball in the cover contains at least one point of $\pi E_{N}$. 
For each $i$, we choose $x_i\in\pi E_N\cap B_{n_{i}}(z_{i},e^{-n_{i}r})$, thus
\begin{center}
    $B_{n_i}(z_i,e^{-n_ir})\subset B_{n_i}(x_i,2e^{-n_ir})\subset B_{n_i-k}(x_i,e^{-(n_i-k)r})$.
\end{center}
Since $n_i-k\geq N_0$, by (\ref{40}),
\[
\begin{aligned}
&\hat\mu_{\hat y}^u
(\pi^{-1}B_{n_i}(z_i,e^{-n_i r}))\\
&\quad\leq
\hat\mu_{\hat y}^u
(\pi^{-1}B_{n_i-k}(x_i,e^{-(n_i-k)r}))\\
&\quad\leq e^{-(n_i-k)(s-\epsilon)}\\
&\quad=e^{k(s-\epsilon)}
e^{-n_i(s-\epsilon)}.
\end{aligned}
\]
Then
\[
    \begin{aligned}
\sum_i e^{-n_i(s-\epsilon)}
&\geq e^{-k(s-\epsilon)}
\sum_i\hat\mu_{\hat y}^u
(\pi^{-1}B_{n_i}(z_i,e^{-n_i r}))\\
&\geq e^{-k(s-\epsilon)}
\hat\mu_{\hat y}^u(\hat E_{N_0})\\
&>0.
\end{aligned}
\]
Consequently, $M^{s-\epsilon}_{N,r}(f,\pi E_{N_{0}})\geq e^{-k(s-\epsilon)}\hat{\mu}_{\hat{y}}^{u}(E_{N_{0}})>0$ for any $N\ge N_{0}+k$, hence
\begin{center}
    $M^{s-\epsilon}_{r}(f,\pi E_{N_{0}})=\lim\limits_{N\rightarrow\infty}M^{s-\epsilon}_{N,r}(f,\pi E_{N_{0}})\geq e^{-k(s-\epsilon)}\hat{\mu}(E_{N_{0}})>0$.
\end{center}
 Therefore, $h_{r}^{B}(f,\pi E_{N_{0}})\geq s-\epsilon$. Since $E_{N_{0}}\subset E_{N}$, it implies 
 \begin{center}
     $h_{r}^{B}(f,\pi E_{N})\geq h_{r}^{B}(f,\pi E_{N_{0}})\geq s-\epsilon$.
 \end{center}
 Let $\epsilon\rightarrow0$, we finish the proof.
    \end{proof}

\section*{Acknowledgments}
  This work is partially supported by the Postgraduate Research \& Practice Innovation Program of Jiangsu Province (Grant No. 26CXJH5829) and NSFC (12571202). I would like to thank Professor Yong-Luo Cao for the guidance on this paper, and I would also like to thank Professor Chang-Guang Dong and Dr. Qiu-Jie Qiao for their valuable suggestions regarding this paper.
  
\bibliographystyle{abbrv} 
\bibliography{reference}

	\end{document}